\documentclass[11pt,letterpaper,reqno]{amsart}
\usepackage{amsmath,amssymb,amsthm}
\usepackage[T1,OT1]{fontenc}
\usepackage[dvipsnames]{xcolor}
\usepackage{microtype,cite}
\usepackage[margin=1in]{geometry}
\usepackage[pagebackref=true,colorlinks=false]{hyperref}
\hypersetup{pdfborder={0 0 0.65},linkbordercolor={1 0 0},
 citebordercolor={0 0.65 0},urlbordercolor={0 0 1},
 pdftitle={On the Bourgain\textendash Rudnick Restriction Conjecture for Toral Eigenfunctions},
 pdfauthor={Xitao Gao, Cheng Zhang, Junyong Zhang},
 pdfsubject={Restriction estimates for toral eigenfunctions},
 pdfkeywords={Toral eigenfunctions, restriction estimates, lattice points, oscillatory integrals}}
\renewcommand*{\backref}[1]{}

\renewcommand*{\backrefalt}[4]{\ifcase #1\relax\else\space{\footnotesize #2}\fi}

\newcommand{\arxiv}[1]{\href{https://arxiv.org/abs/#1}{arXiv\,\nolinkurl{#1}}}
\DeclareRobustCommand{\Thmref}[1]{\mbox{\hyperref[#1]{Theorem~\ref*{#1}}}}
\DeclareRobustCommand{\Lemref}[1]{\mbox{\hyperref[#1]{Lemma~\ref*{#1}}}}
\DeclareRobustCommand{\Propref}[1]{\mbox{\hyperref[#1]{Proposition~\ref*{#1}}}}
\allowdisplaybreaks[2]
\newtheorem{theorem}{Theorem}[section]
\newtheorem{proposition}[theorem]{Proposition}
\newtheorem{lemma}[theorem]{Lemma}
\numberwithin{equation}{section}
\newcommand\R{\mathbb R}
\newcommand\Z{\mathbb Z}
\newcommand\T{\mathbb T}
\newcommand\dd{\,\mathrm d}
\newcommand\eps{\varepsilon}
\DeclareMathOperator{\dist}{dist}
\DeclareMathOperator{\supp}{supp}
\newcommand{\Y}{\mathsf Y}
\newcommand{\ltx}{\lesssim_{\!*}}

\newcommand{\emailtext}[1]{{\fontencoding{T1}\fontfamily{lmtt}\selectfont
  \hypersetup{pdfborder={0 0 0}}\href{mailto:#1}{#1}}}

\begin{document}
\title[The Bourgain--Rudnick Restriction Conjecture]{On the Bourgain--Rudnick Restriction Conjecture\\
for Toral Eigenfunctions}
\author[X. Gao]{Xitao Gao}
\address{Xitao Gao, Department of Mathematics, Beijing Institute of Technology, Beijing 100081, People's Republic of China}
\email{\emailtext{xitao\_gao@bit.edu.cn}}

\author[C. Zhang]{Cheng Zhang}
\address{Cheng Zhang, Yau Mathematical Sciences Center, Tsinghua University, Beijing, 100084, People's Republic of China}
\email{\emailtext{czhang98@tsinghua.edu.cn}}

\author[J. Zhang]{Junyong Zhang}
\address{Junyong Zhang, Department of Mathematics, Beijing Institute of Technology, Beijing 100081, People's Republic of China}
\email{\emailtext{zhang\_junyong@bit.edu.cn}}
\date{}

\begin{abstract}
We prove a uniform $L^2$ upper bound for restrictions of normalized
eigenfunctions of the flat torus $\T^d$ to smooth compact hypersurfaces
with nowhere vanishing Gauss--Kronecker curvature.
This establishes the upper bound conjectured by Bourgain and Rudnick
for this class of hypersurfaces in every dimension $d\ge2$.
For hyperplane patches, we obtain the conjectured upper bound up to
a factor of $(\log\lambda/\log\log\lambda)^{(d-1)/2}$ as the frequency
$\lambda$ tends to infinity, with a constant independent of the normal direction.
\end{abstract}
\maketitle

\section{Introduction}

Let $\T^d=\R^d/\Z^d$, $d\ge2$, be the flat torus of volume one.
Let $\Sigma\subset\T^d$ be a smooth compact hypersurface patch
with induced measure $\dd\sigma$ and smooth extension across its
boundary. Let $u$ be an eigenfunction of frequency $\lambda$,
\begin{equation}\label{eigen}
 -\Delta u=4\pi^2\lambda^2 u,\qquad \lambda\ge2.
\end{equation}
On a closed Riemannian manifold, the $L^2$ norm of the restriction of an
$L^2$-normalized eigenfunction to a smooth hypersurface is
$O(\lambda^{1/4})$, with an improved bound of $O(\lambda^{1/6})$ when
the second fundamental form is definite \cite{BGT,Hu,HT}.
On the flat torus, Bourgain and Rudnick \cite[Conjecture~1.9]{BR}
conjectured that this norm is bounded above by a constant depending
only on the real analytic hypersurface $\Sigma$. If $\Sigma$ has
nowhere vanishing curvature, they further conjectured that this norm
is bounded below by a positive constant depending only on $\Sigma$
at all sufficiently high frequencies.

In dimensions two and three, Bourgain and Rudnick
\cite[Main Theorem]{BR} proved both inequalities at high frequencies
for real analytic hypersurfaces of nowhere vanishing curvature.
In every dimension $d\ge2$, Huang and the second author
\cite[Theorem~6]{HZ} proved the conjectured upper bound for hyperplane
patches with a fixed rational normal direction.
It is natural to ask whether this upper bound holds for every smooth
hypersurface. See also Burq, Germain, Sorella and Zhu
\cite[Section~2.2, Question~(2)(a)]{BGSZ}.

Hezari and Rivi\`ere \cite[Corollary~2.2]{HR} proved equidistribution
along smooth closed oriented embedded hypersurfaces with nonzero
principal curvatures for a density-one subsequence of any
orthonormal eigenbasis. Demeter \cite[Theorem~1.2]{Dem} proved
the upper bound for every eigenfunction in dimension four when $\Sigma$
is the paraboloid parametrized by $x\mapsto(x,|x|^2/2)$,
$x\in[-1,1]^3$. In this paper, we continue the study of the Bourgain--Rudnick restriction conjecture for general smooth hypersurfaces in arbitrary dimension.

We use $|\cdot|$ for absolute value, Euclidean length or measure.
For $A,B\ge0$ write $A\lesssim B$ or $B\gtrsim A$ if $A\le CB$
uniformly in frequency and scales, and $A\approx B$ if also $B\lesssim A$. We write $A\gg B$
or $B\ll A$ if $A\ge CB$ for a sufficiently large fixed $C$.

\begin{theorem}\label{main}
Let $\Sigma\subset\T^d$ be a smooth compact hypersurface patch
with nowhere vanishing Gauss--Kronecker curvature.
Then every solution of \eqref{eigen} satisfies
\begin{equation}\label{br}
 \|u\|_{L^2(\Sigma)}\le C_\Sigma\|u\|_{L^2(\T^d)}.
\end{equation}
\end{theorem}

\Thmref{main} proves the upper bound conjectured by Bourgain and Rudnick
and answers the question in \cite{BGSZ} for this class of hypersurfaces. A finite cover gives the result for
closed hypersurfaces. The bound \eqref{br} is sharp in $\lambda$, as shown
by the plane waves $u(x)=e^{2\pi i m x_1}$, $m\in\Z$. \vspace{0.2cm}

\emph{Idea of the proof of \Thmref{main}.}
Bourgain and Rudnick \cite{BR} expand the squared restriction norm and,
in dimension three, exploit cancellation in double exponential sums to
control pairs of widely separated frequencies. A common feature of
Demeter's proof for the paraboloid in $\T^4$ and ours is the
decomposition of the restriction operator according to the normal
component of the frequency. Almost orthogonality then reduces the
problem to estimates on individual frequency caps. In dimensions two
and three, we conclude by stationary phase and lattice point counts.

The main difference lies in the estimates on individual caps.
Demeter combines lattice point counts with the fractal restriction
theorem of Du and Zhang \cite[Theorem~1.6]{DZ}, taking advantage of the
fact that the vertical slices of the paraboloid are themselves paraboloids.
As Demeter points out \cite[pp.~3--4]{Dem}, even for a general hypersurface
with definite second fundamental form, slicing introduces additional
phase terms that depend nonlinearly on the projected frequencies and
vary along the slice. Consequently, existing restriction estimates for
fixed surfaces do not apply directly. For hypersurfaces of mixed
signature, the projected slices may even have degenerate curvature.

To overcome these difficulties, we develop an approach that exploits
the arithmetic structure of the frequency set directly in the analysis
of oscillatory integrals. Our proof does not rely on the Du--Zhang
theorem. The key observation is that integer translations in a coordinate
direction preserve the exponential sum. Writing the frequency cap as a
graph over the remaining $d-1$ coordinates, we extend each translated
operator to all lattice points in the projected cap and average these
extensions. They agree on the original frequencies. To estimate the
average, we compose each extension with the adjoint of another.
After Poisson summation, stationary phase in the frequency variables
and an $L^2$ oscillatory integral estimate in the section variables give
decay in the difference $j$ of the translation parameters.
For a cap of diameter $K$ and $|j|\le\lambda/K$, the decay factor
on projected sections of codimension $c=1,2$ is
$(1+K^2|j|/\lambda)^{-c/2}$, up to an arbitrarily small power loss
for rough sections. The required definiteness comes from the curvature
of the frequency sphere.

A difficulty with integer averaging is that the induced translations
on the projected torus may return frequently to a neighborhood of the
projected section. Such returns increase the bound for the averaged
operator, but the resulting overlap also yields a compensating gain
in the estimate for the input mass. We balance these two effects by
choosing the averaging scale to maximize a weighted return density.

When the second fundamental form has mixed signature, the normal
curvature may vanish in some tangent directions. We therefore choose
the cap size using successive directional derivatives of the normal
component. Where the normal curvature is small, we exploit a nonvanishing
mixed derivative to construct lower-dimensional sections and combine
oscillatory integral estimates with lattice differencing or propagation
of the critical point equations. \vspace{0.2cm}

For hyperplane patches with arbitrary normal directions, Huang and
the second author \cite[Theorems~1 and~4]{HZ} obtained losses of
$(\log\lambda)^{1/2}$ in dimension two and $\lambda^{1/12+\eps}$
in dimension three for any $\eps>0$.
More recently, the second author and Zhu \cite[Theorem~1.3(i)]{ZZ} obtained a loss of $\lambda^{1/8+\eps}$ for $d\ge4$. Our second result reduces these polynomial losses in dimensions $d\ge3$ to a logarithmic factor, uniformly in the normal direction.

Let
\begin{equation}\label{logscale}
 \mathcal L(\lambda)=\frac{\log(10+\lambda)}{\log\log(10+\lambda)}.
\end{equation}

\begin{theorem}\label{flat}
Let $\Sigma\subset\T^d$ be a compact hyperplane patch.
Then every solution of \eqref{eigen} satisfies
\begin{equation}\label{flatest}
 \|u\|_{L^2(\Sigma)}
 \lesssim_\Sigma\mathcal L(\lambda)^{(d-1)/2}\|u\|_{L^2(\T^d)} .
\end{equation}
The implicit constant is uniform under translations and rotations of a fixed lifted patch.
\end{theorem}

\emph{Idea of the proof of \Thmref{flat}.}
As in \cite{HZ,ZZ}, we reduce the restriction estimate to counting lattice points on a sphere inside a tube of bounded radius. Huang and the second author use a Jarník-type geometric decomposition, while the second author and Zhu use slicing and packing with a recurrence based on pair counting. We instead estimate all the tube points simultaneously using a single polynomial evaluation determinant, following Bombieri and Pila \cite{BP,BL}.

The improvement comes from combining the sphere equation with an integer-valued binomial basis. Modulo lower-degree terms, the sphere equation reduces the axial degree to at most one, preventing higher powers of $\lambda$ from entering the column bounds. The factorial denominators then make higher-degree columns small at the threshold $J\approx\mathcal L(\lambda)$. Since the columns below this threshold have rank $O(J^{d-1})$, Hadamard's inequality and the integer determinant lower bound yield $O(J^{d-1})$ points. Schur's test then gives \eqref{flatest}.

\subsection*{Organization}
Section~\ref{sec:main} deduces \Thmref{main} from four propositions.
Section~\ref{sec:pre} gives the estimates for sections and integer
averages. Section~\ref{sec:bands} reduces restriction to caps.
Sections~\ref{sec:zpower}--\ref{sec:shgain} treat the three ranges
of cap parameters.
Section~\ref{sec:flat} proves \Thmref{flat} by the determinant method.

\subsection*{Acknowledgments}
The authors are partially supported by National Key R\&D Program of China 2024YFA1015300
and NSFC Grant 12371097 and 12531005.

\section{Proof of \Thmref{main}}\label{sec:main}

For $t\in\R$ and $\lambda$ as in \eqref{eigen} define
\[
 e(t)=\exp(2\pi it),\qquad E_\lambda=\{\xi\in\Z^d:|\xi|=\lambda\}.
\]
The eigenvalue equation and Parseval's identity give
\begin{equation}\label{fourier}
 u(x)=\sum_{\xi\in E_\lambda}b_\xi e(\xi\cdot x),\qquad
 \|u\|_{L^2(\T^d)}=\|b\|_{\ell^2(E_\lambda)}.
\end{equation}
Write $\|\cdot\|_2$ for $L^2$ and $\ell^2$ norms and $\|\cdot\|$ for
operator norms. Unspecified $c,C>0$ may vary. Bounded $\lambda$ follows by Cauchy--Schwarz.

Assume the hypotheses of \Thmref{main}.
In an orthonormal frame at a point of $\Sigma$ write a small
lifted patch as
\[
 x(w)=(w,G(w)),\qquad w\in\R^{d-1},\quad
 \nabla G(0)=0,\qquad |\det G''|\gtrsim1 .
\]
Absorb translations in $b$ by modulation. For a smooth cutoff
$\chi_{\rm ch}$ compactly supported in the chart define
$\mathcal R b(w)=\chi_{\rm ch}(w)u(x(w))$. The density $(1+|\nabla G|^2)^{1/2}$ is bounded. For a vector $v$ write $v_\parallel,v_\perp$ for its horizontal and vertical components in this frame and put
\begin{equation}\label{jets}
 X_v=v_\parallel\cdot\nabla_w,\qquad
 g_0(w,v)=v_\perp-X_vG(w),\qquad
 g_i(w,v)=X_v^ig_0(w,v)\quad(i\ge1).
\end{equation}
Thus $g_0$ is the unnormalized normal component and
$-g_1=v_\parallel\cdot G''v_\parallel$.
On a cap of diameter $H$ the direction varies by $O(H/\lambda)$.
We localize $g_0$ to width $s\ge H/\lambda$ and differentiate on
length $1/T$ along $X_v$, with $s/T=1/H$.

For $d\ge4$ fix $0<\kappa_1<1/40$ sufficiently small depending only on $d$. Choose an integer $k$ so
that $\kappa=1/(k+1)<\kappa_1/4$. Take $H,T$ dyadic (powers of two) with
\begin{equation}\label{par}
 H^\kappa\lesssim T\lesssim\sqrt H,\qquad H^2\le\lambda T,
 \qquad s=T/H,\quad a=sT .
\end{equation}
In particular, $H/\lambda\le s$, $a\lesssim1$ and
$H\lesssim\lambda^{2/3}$. Frequency cubes have sides parallel to the lattice axes. Let $Q$ be a cube of diameter $H$,
choose a unit vector $\omega$ with $\lambda\omega\in Q\cap E_\lambda$ and evaluate $g_i$ at
$(w,\omega)$. Fix the implicit constants in the following bounds. Let
$c_1>0$ be small and $\Omega$ a measurable set in the chart on which
\begin{equation}\label{strip}
 |g_0|\lesssim s,\qquad |g_1|\lesssim a,\qquad
 \max_{1\le j\le k}\frac{|g_j|}{sT^j}\ge c_1
 \quad\text{if }T>H^{\kappa_1}.
\end{equation}
The first two bounds apply for all $T$. We call $1\le j\le k$ active if
$|g_j|\ge c_1sT^j$.
Work on a smaller chart and allow fixed enlargements
of upper bounds and decreases of $c_1$ in smooth majorants. Let
\begin{equation}\label{D}
 D_Q(\Omega)=\sup_{\|b\|_2=1}\int_\Omega
 \bigg|\sum_{\xi\in E_\lambda\cap Q}b_\xi e(\xi\cdot x(w))\bigg|^2\dd w,
 \qquad D(H,T)=\sup_{Q,\omega,\Omega}D_Q(\Omega).
\end{equation}

\begin{proposition}\label{reduce}
For $d=2,3$, $\|\mathcal R\|\lesssim1$. For $d\ge4$,
\begin{equation}\label{reduction}
 \|\mathcal R\|\lesssim1+\sum_{H,T}D(H,T)^{1/2},
\end{equation}
where the sum runs over \eqref{par} with $H$ large.
\end{proposition}

In the next three propositions $d\ge4$, $H$ is large and $c>0$ may vary.

\begin{proposition}\label{slowT}
If $T\le H^{\kappa_1}$, then $D(H,T)\lesssim H^{-c}$.
\end{proposition}
\begin{proposition}\label{moderate}
For some $\alpha=\alpha(d)\in(0,1/3)$,
\begin{equation}\label{s:gain}
 a\ge H^{-\alpha}\quad\Longrightarrow\quad
 D(H,T)\lesssim H^{-c}+(HT/\lambda)^{1/4}.
\end{equation}
\end{proposition}

\begin{proposition}\label{fi:first}
For the same $\alpha$, if $T>H^{\kappa_1}$ and $a<H^{-\alpha}$,
then $D(H,T)\lesssim H^{-c}$.
\end{proposition}

\begin{proof}[Proof of \Thmref{main}]
By a finite cover and \Propref{reduce}, it suffices to bound
the sum in \eqref{reduction} for $d\ge4$.
Applying Propositions~\ref{slowT}--\ref{fi:first} with the smallest $c$
and summing first over $T\lesssim\sqrt H$, we get
\[
 \sum_{H,T} D(H,T)^{1/2}
 \lesssim \sum_{H\ge1}(1+\log H)H^{-c/2}
       +\sum_{H\lesssim\lambda^{2/3}}(H^{3/2}/\lambda)^{1/8}
 \lesssim1 .\qedhere
\]
\end{proof}

\abovedisplayskip=4.5pt plus 4pt minus 1.5pt
\belowdisplayskip=\abovedisplayskip
\section{Preliminaries}\label{sec:pre}

\subsection{Basic estimates}
Write $\pi_V$ for orthogonal projection onto $V$ and
$\mathcal N_r(E)=\{x:\dist(x,E)\le r\}$ for the closed $r$-neighborhood
of $E$ in Euclidean space or on the torus. We abbreviate
$\mathcal N_r(\Gamma)$ to $\Gamma_r$. Inner products are linear in the
first variable. We order self-adjoint operators by their quadratic
forms and apply Schur's test also to matrices of block norms.
Our Fourier transform and Fourier coefficients use $e(-x\cdot\xi)$.
A unit polynomial is a trigonometric polynomial of $L^2$ norm one
on $\T^{d-1}$.

Write $A\ltx B$ or $A=O_{\!*}(B)$ if $A\le C_\delta H^\delta B$
for every $\delta>0$. Chart sizes and derivative orders may depend on
$\delta$. Subscripts on smooth maps denote partial derivatives.
Use $O_{C^m}(b)$ for a $C^m$ norm $\le C_m b$.
Negligible means $O_D(H^{-D})$ for every fixed $D>0$.
Take chart majorants on fixed enlargements. Differentiation and iteration
orders are integral. We use Poisson summation for smooth compactly
supported functions.
For smooth amplitudes of fixed compact support, a real phase
$\varphi$ with $|\nabla\varphi|\gtrsim1$ gives decay of every order
by integration by parts. Near a nondegenerate critical point
$\zeta_*$ in $\R^l$, stationary phase
\cite[Theorem~7.7.5]{Hor} gives, for a smooth local amplitude $\psi$ and $J\ge1$,
\begin{equation}\label{sp}
 \int e(J\varphi(\zeta))\psi(\zeta)\dd\zeta
 =J^{-l/2}e(J\varphi(\zeta_*))b_J+O_D(J^{-D}) .
\end{equation}
After translation to $\zeta_*$ the Morse lemma with parameters removes
the critical value and leaves parameter derivatives on the transformed
amplitude. Thus $b_J$ and its parameter derivatives are bounded for
uniformly smooth data and bounded inverse Hessian. Off the critical
set extra integrations by parts absorb any fixed number of derivatives.
For a smooth phase $\Phi$ with invertible $\Phi_{xz}$ and smooth
amplitude $c$ supported in small boxes in $\R^l\times\R^l$,
integration in $z$ and Schur give the operator estimate
\begin{equation}\label{mixed:op}
 T_J(x,z)=e(J\Phi(x,z))c(x,z),\quad
 |(T_JT_J^*)(x,x')|\lesssim_D(1+J|x-x'|)^{-D},\quad
 \|T_J\|\lesssim J^{-l/2}.
\end{equation}

\subsection{An oscillatory integral estimate}\label{lipproof}
Over unit $n$-cubes with coordinates $x,z$ take measures
$\dd\mu=\dd x\,\dd\mu_x$, $\dd\nu=\dd z\,\dd\nu_z$ with fiber masses
at most $M_1,M_2$. Let $X,Z$ be bounded measurable maps from the
respective spaces into $\R^m$.

\begin{lemma}\label{lip}
Fix $J,B\ge1$ and a linear map $P:\R^n\to\R^m$ with $\|P\|\lesssim1$.
Assume for all pairs on each side that
\begin{equation}\label{rough}
 |\Delta X-P\Delta x|\le\eta|\Delta x|+B/J,\qquad
 |\Delta Z-P\Delta z|\le\eta|\Delta z|+B/J .
\end{equation}
Let $\Phi$ be smooth and real. On a fixed neighborhood of the product
of the convex hulls of the images, assume $\Phi_{XZ},c$ have bounded
smooth norms and
\begin{equation}\label{lip:cond}
 \|\Phi_{XZ}-B_0\|_\infty\le\eta,\qquad
 \|(P^TB_0P)^{-1}\|\lesssim1
\end{equation}
for a constant matrix $B_0$. For $\eta$ sufficiently small depending on $\eps>0$, the operator
$T$ with kernel $e(J\Phi(X,Z))c(X,Z)$ satisfies
\begin{equation}\label{fibop}
 \|T\|_{L^2(\nu)\to L^2(\mu)}
 \lesssim_\eps (M_1M_2)^{1/2}B^nJ^{-n/2+\eps}.
\end{equation}
\end{lemma}

\begin{proof}
Normalize $M_1=M_2=1$. Split both bases into cubes of side
$\ell=1/\lceil C B\rceil$ with $C$ fixed large. Rescale each
nonempty pair and its image increments by $1/\ell$, dividing
the pulled back phase by $\ell^2$. The new parameter is $J'=J\ell^2$,
the mixed Hessian is unchanged, and $B/(J\ell)\le1/J'$.
The norm factor $\ell^n$ cancels the block Schur cost $\ell^{-n}$.
If $J'\le1$, then $B^nJ^{-n/2}\gtrsim1$ and size suffices.
Otherwise write $J$ for $J'$ and take $B=1$.

For each component $g$ of $X-Px$ replace it on the full cube by
\[
 \widetilde g(x)=\inf_w\{g(w)+\eta|x-x(w)|\},\qquad
 0\le g(w)-\widetilde g(x(w))\le1/J ,
\]
where $w$ runs over the original points and the bound follows from
\eqref{rough}. Do the same for $Z$, obtaining maps $X_0,Z_0$ with
Lipschitz errors $O(\eta)$ and no additive errors. In the original
coordinates the fixed boxes used below enlarge the images by $O(\ell)$,
within the given neighborhood for large $C$. By modulation subtract
$\Phi(X,Z_*)+\Phi(X_*,Z)-\Phi(X_*,Z_*)$ at fixed image points.
The remaining phase and all its derivatives are controlled by
the smooth norms of $\Phi_{XZ}$.
With $u=J(X-X_0)$, $v=J(Z-Z_0)$, the difference
$J[\Phi(X_0+u/J,Z_0+v/J)-\Phi(X_0,Z_0)]$ has bounded smooth norms
in $(X_0,Z_0,u,v)$ by the mean value formula.
Expand its exponential times $c$ in a summable Fourier series on
fixed boxes with smooth cutoffs. Each character separates the sides.
Cauchy--Schwarz in the fibers reduces to $X_0,Z_0$ on full cubes
with Lebesgue measure and $c=1$. Drop the subscripts.

Let $\mathfrak D(r)=\sup_I\|\mathbf1_I T\|$ over output cubes of side $r$.
Take $A$ a large integer and $\eta\le A^{-1-n/2}$. We prove
\begin{equation}\label{lip:iter}
 \mathfrak D(r)\le C_1\mathfrak D(r/A)\qquad(A/J\le r\le1)
\end{equation}
with $C_1$ independent of $A$. Split $I$ into $A^n$ children $I_i$
centered at $x_i$ and tile the input at side $s=1/\lceil Jr/A\rceil$,
so $A/2\le Jrs\le A$. Write $X_i=X(x_i)$ and $Q_w$ for the input
cube containing $w$. For $g\in L^2$,
\begin{equation}\label{liprow}
 \sum_i\bigg|\int_{Q_w}e(J\Phi(X_i,Z(z)))g(z)\dd z\bigg|^2
 \lesssim s^n\int_{Q_w}|g|^2\dd z .
\end{equation}
Indeed subtract the phase for $i=1$ and then the value at $w$.
Integrating $\Phi_{XZ}$ over the two image segments gives
$J(x_i-x_1)^TP^TB_0P(z-w)+O(Jrs\eta)$.
In $(z-w)/s$ the frequencies are separated by $\gtrsim Jrs/A\gtrsim1$
by \eqref{lip:cond}. With a smooth majorant, Schur's test bounds
the Gram matrix by $O(s^n)$, hence the row operator by $O(s^{n/2})$. The error over $A^n$ rows costs
$O(s^{n/2}A^{1+n/2}\eta)$ by Cauchy--Schwarz, proving \eqref{liprow}.

For $x\in I_i$ insert $1=s^{-n}\int_{Q_z}\dd w$ in $Tf$.
With $Z_w=Z(w)$, $u=A(X-X_i)/r$, $v=(Z-Z_w)/s$, the phase left
after removing $J[\Phi(X,Z_w)+\Phi(X_i,Z)-\Phi(X_i,Z_w)]$ is
\[
 (Jrs/A)\int_0^1\!\!\int_0^1
 u^T\Phi_{XZ}(X_i+t(r/A)u,Z_w+t'sv)v\dd t\dd t'.
\]
Expand the exponential of this remainder in characters
$e_k(u)e_l(v)$ on fixed boxes containing these bounded variables,
$e_k(u)=e(k\cdot u/L)$ for period $L$ and integral indices.
Smooth cutoffs give coefficients $c_{i,k,l}(w)$ of uniform rapid
decay. Up to output modulation each mode is $Tf_i$ on $I_i$, with
\[
 f_i(w)=s^{-n}c_{i,k,l}(w)e(-J\Phi(X_i,Z_w))
 \int_{Q_w} e(J\Phi(X_i,Z))e_l(v)f(z)\dd z .
\]
For fixed $w$, $e_l(v)$ is independent of $i$. Thus \eqref{liprow}
bounds $\sum_i|f_i(w)|^2$ by
$C_M(1+|k|+|l|)^{-M}s^{-n}\int_{Q_w}|f|^2$.
Integration over $w$ cancels $s^{-n}$. Apply $\mathfrak D(r/A)$ on the disjoint
$I_i$ and sum the modes. Since $Jrs/A\le1$, the Fourier bounds and
hence $C_1$ in \eqref{lip:iter} are independent of $A$.
Choose $A$ with $C_1\le A^\eps$, then $\eta$ small. Iterate to
$r<A/J$ and use $\mathfrak D(r)\le r^{n/2}$. Restoring the original $J$ gives
\eqref{fibop} since $(J\ell^2)^{-n/2+\eps}\lesssim B^nJ^{-n/2+\eps}$.
\end{proof}

\subsection{Integer times}
In the cap estimates use \eqref{par} and a signed permutation so that
$\omega_d\ge1/\sqrt d$. For a frequency cube of diameter
$O(K)$, $1\le K\lesssim H$, center the cap at a shell point
$\xi_c=\lambda v$ in the cube. The center lies within $O(H)$ of
$\lambda\omega$, so $v_d\gtrsim1$. Primes denote the first $d-1$
lattice coordinates. Let
\begin{equation}\label{coords}
 N=\lambda/K,\qquad \theta=v'/v_d,\qquad
 \Y x=x'-\theta x_d,\qquad \ker\Y=\R v.
\end{equation}
For a bounded lift $x(w)$ in lattice coordinates write
$Y(w)=\Y x(w)$ and $\mathfrak t(w)=x_d(w)$.
Subdivide the charts so that both $Y$ and $\mathfrak t$ have diameter less than $1/4$.
In a ball $|p|\lesssim K$ let
\begin{equation}\label{root}
 F(p)=\sqrt{\lambda^2-|\xi_c'+p|^2}-(\xi_c)_d+\theta\cdot p .
\end{equation}
For $\xi$ in the cap let $p=\xi'-\xi_c'$. Then
\begin{equation}\label{cong}
 F(p)-\theta\cdot p\in\Z,\qquad
 (\xi-\xi_c)\cdot x=p\cdot Y+\mathfrak t F(p).
\end{equation}
We have $F(0)=0$ and $\nabla F(0)=0$. For $\zeta$ in a fixed ball set
$F_K(\zeta)=\lambda K^{-2}F(K\zeta)$, $u=v'+\zeta/N$ and
$\varrho=(1-|u|^2)^{1/2}\gtrsim1$. Then
\begin{equation}\label{hess:q}
 -F_K''(\zeta)=\varrho^{-1} I+\varrho^{-3}uu^T,\qquad
 \|F_K\|_{C^m}\lesssim_m1.
\end{equation}
For $n\in\Z$ and a smooth cutoff $\chi$ in a fixed ball define the operator
$A_n$ on sequences $c=(c_p)_{p\in\Z^{d-1}}$ by
\begin{equation}\label{An}
 (A_n c)(w)=\sum_{p\in\Z^{d-1}}\chi(p/K)c_p\,
 e\big(p\cdot Y(w)+\mathfrak t(w)F(p)+n(F(p)-\theta\cdot p)\big).
\end{equation}
On the frequencies of \eqref{cong} all integer times give the same
operator. Since the cap lies on the upper graph, the projection
$\xi\mapsto p$ is injective. Spatial cutoffs act on the output.

\begin{lemma}\label{products}
Let $c=1$ or $2$. Consider two sections over bounded sets in
$\R^{d-1-c}$ with fiber masses at most $m_*$ relative to $\dd z$.
Assume that each lifted $Y$-image has diameter $<1/4$ and that
$\mathfrak t$ on both sections takes values in one interval of
length $<1/4$. On each section assume
\begin{equation}\label{prod:geo}
 |\Delta Y-P\Delta z|+N^{-1}|\Delta\mathfrak t|
 \le\iota|\Delta z|+C/K
\end{equation}
for the same linear map $P$ with $|Pz|\approx|z|$.
If $\iota$ is sufficiently small depending on $\eps>0$, then for $j=n-n'$ with $|j|\le N$,
\begin{equation}\label{prod}
 \|A_n A_{n'}^*\|\lesssim_\eps H^\eps m_* K^c(1+K|j|/N)^{-c/2}.
\end{equation}
The loss $H^\eps$ is absent for smooth graphs $(Y,\mathfrak t/N)$
with bounded derivatives satisfying \eqref{prod:geo} with $C=0$ on enlarged boxes.
\end{lemma}
\begin{proof}
Poisson summation gives a sum over $\ell\in\Z^{d-1}$
of the following terms, with primes denoting the second endpoint,
\begin{equation}\label{poisson}
 K^{d-1}\int |\chi(\zeta)|^2 e\big(KV\cdot \zeta+
 (K/N)(j+\mathfrak t-\mathfrak t')F_K(\zeta)\big)\dd \zeta,\qquad
 V=Y-Y'-j\theta-\ell .
\end{equation}
At either endpoint with the other fixed, $|V|\le R$ has measure
$O(m_*R^{d-1-c})$ for $R\ge K^{-1}$ by the diameter bound in
\eqref{prod:geo}. Take $K$ large, since bounded $K$ follows by size.

For $j=0$ work on one section. Then
\[
 |\Delta z|\lesssim|\Delta Y|+K^{-1},\qquad
 N^{-1}|\Delta\mathfrak t|\lesssim\iota|\Delta Y|+K^{-1}.
\]
For $|V|\gg K^{-1}$ these bounds and $|\Delta Y|<1/4$ give a
gradient of size $\gtrsim K|V|$ in \eqref{poisson} and higher
derivatives $O_l(K|V|)$, provided $\iota$ is small. Integration by parts and size
therefore bound each term by $C_DK^{d-1}(1+K|V|)^{-D}$.
Schur's test on dyadic annuli gives $\|A_n\|^2\lesssim m_*K^c$
on each section. Multiplying the two bounds for $\|A_n\|$
gives \eqref{prod} for $j=0$.

For $1\le|j|\le N$ put $L=\max(K^{-1},|j|/N)$. Since
$|\mathfrak t-\mathfrak t'|<1/4$, $|j+\mathfrak t-\mathfrak t'|\approx |j|$.
Split the bases into cubes of side $c_0L$ with $c_0$ small.
For each translate retain the entire block on two cubes if some pair
of points over them satisfies $|V|\le CL$, with $C$ fixed and large.
The lifted diameter bounds leave $O(1)$ translates. For each translate,
\eqref{prod:geo} confines the partners of each cube to a ball of radius
$O(L)$, giving $O(1)$ partners.
Integration by parts and Schur bound the omitted terms by
$O_D(m_*K^{d-1}L^{d-1-c}(KL)^{-D})$, sufficient for $D>2d$.
On retained pairs use size if $KL$ is bounded. Otherwise apply
\eqref{sp} in $\zeta$ at $KL$. In the translated coordinates $(Y,\mathfrak t/N)/L$
the mixed Hessian of the critical value in the projected variables is
\[
 \left(\frac{j+\mathfrak t-\mathfrak t'}{|j|}F_K''(\zeta)\right)^{-1}
\]
at the critical point, by differentiating its equation.
By \eqref{hess:q} this form is definite on $\operatorname{im}P$.
After scaling the bases by $L$, the geometric hypothesis gives
\eqref{rough} with $J=KL$, $B=O(1)$ and linear part $(P,0)$.
Taking $c_0$ small, we can freeze the mixed Hessian and apply
\Lemref{lip}. The resulting bound is
\[
 m_*K^{d-1}L^{d-1-c}(KL)^{-(d-1)/2-(d-1-c)/2+\eps}
 =m_*(K/L)^{c/2}(KL)^\eps .
\]
Schur over the cubes and $KL\lesssim H$ give \eqref{prod}.
For smooth graphs the differentials are within $\iota$ of $(P,0)$.
Extend by smooth cutoffs on the enlarged rescaled boxes and apply
\eqref{mixed:op} there to remove $(KL)^\eps$. Restricting back to
measurable subsets costs nothing.
\end{proof}

\subsection{A hyperplane slice}
\begin{lemma}\label{slice}
Suppose $E$ and $E+w$ lie in a common cap of $E_\lambda$ of diameter
$O(H)$, where $w\ne0$ and $1\le H\lesssim\lambda^{2/3}$.
Let $X:\mathcal I\to\R^d$ be smooth on an enlarged box in $\R^{d-3}$.
If for some $\xi_*\in E$,
\[
 \dist(DX(z)y,\operatorname{span}\{w,\xi_*\})\gtrsim|y|
 \qquad(z\in\mathcal I,\ y\in\R^{d-3}),
\]
then
\begin{equation}\label{z:hyper}
 \int_{\mathcal I}\bigg|\sum_{\xi\in E} b_\xi e(\xi\cdot X(z))\bigg|^2\dd z
 \lesssim\sqrt H\sum_{\xi\in E}|b_\xi|^2.
\end{equation}
\end{lemma}
\begin{proof}
Solve $2\xi\cdot w=-|w|^2$ for a coordinate with maximal $|w_i|$.
Extend the coefficients by zero in the remaining integer coordinates.
The linear part $P$ of the parametrization maps onto
$w^\perp$ with singular values in $[1,\sqrt d]$. The sphere becomes
an ellipsoid of metric $P^TP$ and radius
$(\lambda^2-|w|^2/4)^{1/2}\approx\lambda$ for large $\lambda$.
Use the graph coordinate for which $|(P^T\xi_*)_i|$ is largest. Scaling by $\lambda$
gives a uniformly definite graph Hessian and bounded derivatives.
Up to modulation the phase uses $P^TX$. The ellipsoid normal at the
center is $P^T\xi_*$. Since
$\dist(P^TDXy,\R P^T\xi_*)\gtrsim\dist(DXy,\operatorname{span}\{w,\xi_*\})$,
the projected differential has full rank uniformly.
On sufficiently small boxes both transformed coordinates $Y$ and
$\mathfrak t$ have diameter less than $1/4$. The proof of the smooth
case of \Lemref{products} thus applies with $c=1$.
Since the graph coordinate is integral on the slice, we can again
average over integer times. For $0\le n\le\lambda/H$ the average
$A$ in one lower dimension satisfies
\[
 \|A\|^2\lesssim\frac H\lambda
 \bigg(H+\sum_{1\le j\le\lambda/H}\sqrt{\lambda/j}\bigg)
 \lesssim H^2/\lambda+\sqrt H\lesssim\sqrt H .
\]
On the slice $A$ agrees with the original restriction operator.
\end{proof}

\subsection{Two choices of sections}\label{sec:levels}
Write $\nu$ for the vertical unit vector of the tangent frame.
For small $s$ the bound $|g_0|\lesssim s$ implies
$|\omega_\parallel|\ge1/2$. Use coordinates
\begin{equation}\label{coords:w}
 w=r\omega_\parallel+E\eta,\quad
 E:\R^{d-2}\longrightarrow\omega_\parallel^\perp
 \ \text{isometric},\qquad x_r=\omega-g_0\nu .
\end{equation}
Thus $|Y_r|\lesssim |g_0|+s$ since $|v-\omega|\lesssim H/\lambda\le s$.
Define the linear map $P$ and the rescaled coordinates $Z$ by
\begin{equation}\label{coords:Z}
 P\eta=\Y(E\eta,0),\qquad Z=(Y,\mathfrak t/N).
\end{equation}
Then
$|P\eta|\approx|\eta|$ since $\ker\Y=\R v$, $(E\eta,0)\perp\omega$ and $|v-\omega|\lesssim s$.

Let $M$ be multiplication by any function bounded by one supported
on the enlarged set \eqref{strip}. Write
\begin{equation}\label{cdef}
 \mathcal K_j=M A_n A_{n'}^* M^*,\qquad j=n-n'.
\end{equation}
This depends only on $j$.

Fix $\delta>0$ and an integer $J>k+3/\delta$. Subdivide the $r$ interval into intervals of length
$\ell_0=H^{-\delta}$ and partition by the signs of
$g_1,\ldots,g_J$, assigning zeros to one sign.
For two points $(r,\eta),(r',\eta')$ in one piece let
$b=|\eta-\eta'|$ and let $I_i$ be the interval with endpoints the
two values of $g_i$. For $v_0$ between $r$ and $r'$ one has
\begin{equation}\label{interpolate}
 \dist(g_i(v_0,\eta),I_i)\lesssim b+\ell_0^{J+1-i},
 \qquad 0\le i\le J .
\end{equation}
Start at $i=J$ by smoothness. If $I_{i+1}\subset[0,\infty)$,
then $\partial_r g_i=g_{i+1}\ge-C(b+\ell_0^{J-i})$.
Integrate from both ends, changing $\eta'$ to $\eta$ at cost $O(b)$.
Reverse signs for $I_{i+1}\subset(-\infty,0]$.

When $a$ is small and the strip is nonempty, write $\eta=(y,z)\in\R\times\R^{d-3}$, with the $y$ axis
along $G_{r\eta}$ at the chart center. Set $P_0z=P(0,z)$ and $P_*z=(P_0z,0)$.

\begin{lemma}\label{geom2}
Take two points of one sign piece with $|g_0|\lesssim s$, $|g_1|\lesssim a$.
If $|g_i|\ge\mu\ge H^{-2}$ at both points for some $1\le i\le k$, then
\begin{equation}\label{jet}
 \mu|\Delta r|\lesssim |\Delta g_{i-1}|+|\Delta\eta|.
\end{equation}
For small $a$ we also have, independently of this lower bound,
\begin{equation}\label{comparison}
 |\Delta y|+|\Delta Z-P_*\Delta z|
 \lesssim a|\Delta r|+|\Delta g_0|+(\iota_0+\ell_0)|\Delta z|,
\end{equation}
where $\iota_0$ is arbitrarily small on a sufficiently small chart.
\end{lemma}
\begin{proof}
For $b=|\Delta\eta|\le c\mu$ the lower bound $|g_i|\ge\mu/2$ persists
on the intervening segment by \eqref{interpolate}. Integration
gives \eqref{jet}. For larger $b$ it follows from boundedness.
The same interpolation gives $|g_0|\lesssim s+b$ and $|g_1|\lesssim a+b$
on the segment, since $\ell_0^J\le H^{-3}$. Using $|Z_r|\lesssim|g_0|+s$
and $|\nabla G|\le\iota_0$ gives
\begin{equation}\label{etacomp}
 |\Delta Z-(P\Delta\eta,0)|
 \lesssim s|\Delta r|+(\iota_0+\ell_0)b .
\end{equation}
For small $a$, nonsingularity of $G''$ and $|G_{rr}|\lesssim a$
at the endpoints imply, after the indicated rotation,
\begin{equation}\label{mixed}
 |G_{ry}|\gtrsim1,\qquad |G_{rz}|+|\nabla G|\le\iota_0 .
\end{equation}
Integrating the bound for $g_1$ in $r$ and using
$g_0=\omega_\perp-G_r$, we obtain
\[
 |\Delta y|\lesssim |\Delta g_0|+(a+b)|\Delta r|+\iota_0|\Delta z| .
\]
Since $|\Delta r|\le\ell_0$ and $s\le a$, absorb
$O(\ell_0|\Delta y|)$ and use \eqref{etacomp}.
\end{proof}

For small $a$, \eqref{mixed} gives a smooth inverse to $g_0=u_0$
on slightly enlarged boxes, with bounded derivatives for $|u_0|\lesssim s$,
\begin{equation}\label{psi}
 y=\psi(r,z,u_0),\qquad
 |\psi_z|\lesssim\iota_0,\qquad |\psi_{u_0}|\lesssim1 .
\end{equation}

\begin{lemma}\label{two}
If $T>H^{\kappa_1}$ and $a$ is small, then for $L=|j|/N\le1$,
\begin{equation}\label{one}
 \|\mathcal K_j\|\ltx\min\bigg\{\frac{K}{T\sqrt{1+KL}},\frac{sK^2}{1+KL}\bigg\}.
\end{equation}
\end{lemma}
\begin{proof}
For the first bound split each sign piece by the least active index $i$. By minimality,
$|g_{i-1}|\lesssim sT^{i-1}$, so \eqref{jet} yields
\[
 |\Delta r|\lesssim T^{-1}+|\Delta\eta|/(sT^i).
\]
The fibers over $\eta$ have length $O(T^{-1})$. In \eqref{etacomp}
the term $s|\Delta r|$ costs $O(H^{-1}+T^{-i}|\Delta\eta|)$,
giving \eqref{prod:geo} since $K\lesssim H$. Apply \eqref{prod}
with $c=1$ between the pieces and sum over the $O_\delta(H^\delta)$
pieces on each side.

For the second bound apply \eqref{prod} with $c=2$ to the smooth
$z$ sections in \eqref{psi} at fixed $r,u_0$.
Cauchy--Schwarz in $r,u_0$ costs $O(s)$.
\end{proof}

\subsection{Localizing an integer average}
The shifts in \eqref{An} move the input center by $-n\theta$.
Since $|\nabla F|\lesssim1/N$, the remaining
displacement for $0\le n\le NR$ is $O(R)$ when $NR\ge1$.
On the projected torus we also allow $(Y,\mathfrak t)=(X,0)$.
Let $|M|\le1$ vanish outside a measurable set $W$ and fix
$\Gamma\supset Y(W)$.
Use distance on $\T^{d-1}$. Fix sufficiently large constants $C_1,C_2$. For $0<R\le1$ let
\begin{equation}\label{avg:def}
 \mathcal A_R=\frac{1}{\lfloor NR\rfloor+1}\sum_{0\le n\le NR}M A_n,\qquad
 \mathcal U=\bigcup_{w\in W,\ 0\le n\le NR} B(Y(w)-n\theta,C_2R).
\end{equation}
Throughout, times in such unions are integers. We also write
$\mathcal K_j$ as in \eqref{cdef} for this choice of $M$.
For a fixed set of frequencies satisfying \eqref{cong}, let $f$ range
over unit polynomials on this set. Write
\begin{equation}\label{def:mass}
 \mathcal M(E)=\sup_f\int_E|f|^2.
\end{equation}
Translation preserves $\mathcal M$ since it only modulates the coefficients.

\begin{lemma}\label{average}
Suppose $NR\ge1$ and $KR\ge H^\eta$ for some fixed $\eta>0$.
For $S=MA_0$ restricted to any subset of these frequencies,
\begin{equation}\label{fi:dom}
 SS^*\le 2\mathcal M(\mathcal U)\mathcal A_R\mathcal A_R^*+O_D(H^{-D})I .
\end{equation}
If $\mathcal J=-\mathcal J\subset\{j\in\Z:|j|\le N\min(r,R)\}$ and $Kr\ge H^\eta$,
the part of $\mathcal A_R\mathcal A_R^*$ with $n-n'\in\mathcal J$ has norm at most
\begin{equation}\label{return}
 \frac{1}{NR}\sup_{w\in W}
 \sum_{\substack{j\in\mathcal J\\
 \dist(Y(w)-j\theta,\Gamma)\le C_1r}}\|\mathcal K_j\|+O_D(H^{-D}).
\end{equation}
\end{lemma}
\begin{proof}
For $f$ with frequencies in the chosen subset, \eqref{cong} gives
$S\widehat f=\mathcal A_R\widehat f$. We can replace $f$
on the right by $\mathbf1_{\mathcal U}f$ up to negligible error.
Indeed the kernel acting on $f(X)$ has phase
$p\cdot(Y(w)-n\theta-X)+(n+\mathfrak t)F(p)$. The second term has
$p$-gradient $O(R)$ and higher derivatives $O_l(KR)$ in $p/K$.
Poisson summation and integration by parts off $\mathcal U$
give the claim. Thus $S=\mathcal A_R B+E$, where
$B\widehat f=\widehat{\mathbf1_{\mathcal U}f}$ and
$\|E\|=O_D(H^{-D})$. By Parseval $\|B\|^2\le \mathcal M(\mathcal U)$.
Applying the triangle inequality to $S^*$ and squaring gives
\eqref{fi:dom}.

With $m=1+\lfloor NR\rfloor$ the coefficient of $\mathcal K_j$ in
$\mathcal A_R\mathcal A_R^*$ is $\max(m-|j|,0)/m^2\le1/(NR)$. For $j=0$ both
endpoint indicators equal one since $Y(W)\subset\Gamma$.
For $j\ne0$ we have $|j+\mathfrak t-\mathfrak t'|/N\lesssim r$,
so integration by parts in \eqref{poisson} on $|V|\gg r$
allows us to insert both endpoint indicators. The errors are negligible
even after summation, since the coefficients have total mass one.
Bound each bilinear form by $\|\mathcal K_j\|$ times the product of the
restricted norms and apply Cauchy--Schwarz in $j$ with weights $\|\mathcal K_j\|$.
The two endpoint bounds agree since $\mathcal J=-\mathcal J$ and
$\mathcal K_{-j}=\mathcal K_j^*$, proving \eqref{return}.
\end{proof}

\paragraph{\emph{Choice of radius.}}
The same returns control the input mass.
All radii below range over $r_{\min},2r_{\min},\ldots,R_0\le1$, with $Nr_{\min}\ge1$.
For $X\in\Gamma$ set
\[
 d_r(X)=\frac{\#\{l\in\Z:|l|\le8Nr,\ X+l\theta\in\Gamma_{C_*'r}\}}{Nr}
 \le17,\qquad C_*'\ge C_1 .
\]
Use $X=Y(w)$ or a representative $X\in\Gamma$ within $C_4 r_{\min}$
as in Section~\ref{sec:pack}. For weights $\varpi_r>0$ and $\sigma_0>0$ put
\begin{equation}\label{bal:select}
 \sigma_X=\max\left\{\sigma_0,\ \max_{r_{\min}\le r\le R_0}
                    d_r(X)/\varpi_r\right\}.
\end{equation}
Take $t=R_0$ if $\sigma_X=\sigma_0$ and the largest maximizing radius
otherwise. Group the representatives by $t$ and dyadic $\sigma$
with $\sigma/2<\sigma_X\le\sigma$.
For each group $\mathcal X$ use \eqref{avg:def} at $R=t$ on its output set.
Let $E_t$ be the union of $B(X+l\theta,C_5t)$ over $X\in\mathcal X$
and the returns counted by $d_t(X)$, where $C_5>C_4+C_2$. Then
\begin{equation}\label{shiftmass}
 d_r(X)\le\sigma\varpi_r\quad(r_{\min}\le r\le R_0),\qquad
 \frac{\sigma \mathcal M(\mathcal U)}t
 \lesssim \frac{\sigma_0}{R_0}+\frac{\mathcal M(E_t)}{t\varpi_t}.
\end{equation}
If $\sigma_X=\sigma_0$ anywhere in the group, $t=R_0$,
$\sigma<2\sigma_0$ and $\mathcal M(\mathcal U)\le1$.
Otherwise fix $X_0\in\mathcal U$ and choose $X\in\mathcal X$, $0\le n\le Nt$,
with $\dist(X_0,X-n\theta)<C_5t$. Each of the $Nt d_t(X)$ returns gives
$X_0+(n+l)\theta\in E_t$ with a distinct integer $n+l$. Hence
\[
 \tfrac12 Nt\sigma\varpi_t\,\mathbf1_{\mathcal U}(X_0)
 \le \sum_{|k|\le9Nt}\mathbf1_{E_t}(X_0+k\theta).
\]
Integration against $|f|^2$ bounds the right side by
$O(Nt)\mathcal M(E_t)$, proving \eqref{shiftmass}.

\begin{lemma}\label{bal:lemma}
In \Lemref{average} let $Kr_{\min}\ge H^\eta$, $0<u\le1$ and $r_{\min}^2\le\tau\le1$.
Suppose
\[
 \|\mathcal K_j\|\le C_{\rm av}(|j|/N)^{-u}\qquad(Nr_{\min}<|j|\le NR_0)
\]
and at each radius $R=t$ the part of $\mathcal A_t\mathcal A_t^*$ with $|j|\le Nr_{\min}$ has
norm at most $C_{\rm av}\tau/t$ up to negligible error.
Then for a sufficiently large fixed $C$,
\begin{equation}\label{bal:con}
 \|S\|^2\lesssim C_{\rm av}\log^3(2/r_{\min})
 \left(\frac{\tau}{R_0}+
 \max_{r_{\min}\le r\le R_0}\frac{\mathcal M(\Gamma_{Cr})}{r^u}\right)
 +O_D(H^{-D}).
\end{equation}
\end{lemma}
\begin{proof}
Use $X=Y(w)$, $\varpi_r=r^{u-1}$ and $\sigma_0=\tau$ in
\eqref{bal:select}. Since $d_r\le17$ and $\varpi_r\ge1$, we have $\tau\le\sigma_X\le17$, giving
$O(\log^2(2/r_{\min}))$ disjoint output classes since $\tau\ge r_{\min}^2$.
On one class restrict $S,\mathcal A_t$ to that output, keeping $\Gamma$ fixed.
The short sum is a compression of the original sum and retains its norm
bound. In each shell $Nr/2<|j|\le Nr$ with $r_{\min}<r\le t$, either endpoint
in \eqref{return} admits at most $Nr d_r(X)\le Nr\sigma r^{u-1}$ returns.
Thus, up to negligible errors,
\[
 \|\mathcal A_t\|^2\lesssim \frac{C_{\rm av}\tau}t+
 \frac{C_{\rm av}}{Nt}\sum_{r_{\min}<r\le t}r^{-u}Nr\sigma r^{u-1}
 \lesssim \log(2/r_{\min}) C_{\rm av}\sigma/t .
\]
By \eqref{fi:dom} the class contributes at most $2\mathcal M(\mathcal U)\|\mathcal A_t\|^2$
up to negligible errors. Apply \eqref{shiftmass} with
$E_t\subset\Gamma_{(C_*'+C_5)t}$ and $t\varpi_t=t^u$, then sum over the classes.
\end{proof}

\subsection{Alternating products}
The long differences in $\mathcal A_R\mathcal A_R^*$ need not have positive sum.
In both applications the frequency and time sums are finite.

\begin{lemma}\label{alg}
Let $A_i:\mathcal H_i\to\mathcal H$ and $L_i:\mathcal H\to\mathcal H$
be bounded finite-rank operators with $L_i=L_i^*$ and
$A_iA_i^*\le L_i+rI$ for $i=1,2$ and $r\ge0$.
For every even $m\ge2$,
\[
 \|A_1^*A_2\|\lesssim
 \|(L_1L_2)^{m/2}\|^{1/m}+\sqrt r\max_i\|A_i\|.
\]
\end{lemma}
\begin{proof}
We may restrict to $\mathcal H=\sum_i(\operatorname{im}A_i+\operatorname{im}L_i)$
and $\mathcal H_i=\operatorname{im}A_i^*$. Write $n=\dim\mathcal H$,
$A=\operatorname{diag}(A_1,A_2)$, $L=\operatorname{diag}(L_1,L_2)$
and let $Q$ exchange the two copies of $\mathcal H$.
For $t>\max(r,\|(L_1L_2)^{m/2}\|^{1/m})$, the matrix $tQ-L$ is
invertible since $\|(QL)^m\|=\|(L_1L_2)^{m/2}\|<t^m$.
By continuity from large $t$ it has exactly $n$ positive eigenvalues.
With $B=tQ+rI$ we have
\[
 tQ-L\le B-AA^*\le B .
\]
Thus $B-AA^*$ and $B$ both have $n$ positive and $n$ negative eigenvalues.
Taking the two Schur complements of
$\left(\begin{smallmatrix}B&A\\ A^*&I\end{smallmatrix}\right)$
gives $I-A^*B^{-1}A>0$ by the law of inertia. Since
\[
 B^{-1}=\frac{tQ-rI}{t^2-r^2},\qquad
 A^*QA=\begin{pmatrix}0&A_1^*A_2\\ A_2^*A_1&0\end{pmatrix},
\]
we have $tA^*QA\le(t^2-r^2+r\|A\|^2)I$. The largest eigenvalue of
$A^*QA$ is $\|A_1^*A_2\|$, so $\|A_1^*A_2\|\le t+r\|A\|^2/t$.
If $\sqrt r\ge\|A\|$, use $\|A_1^*A_2\|\le\|A\|^2$ directly.
Otherwise let $t$ decrease to $\max(\sqrt r\|A\|,\|(L_1L_2)^{m/2}\|^{1/m})$.
\end{proof}

\subsection{Short differences and hyperplane slices}

Suppose $|g_0|\le Cs$ somewhere in the chart. Write $\eta=(y,z)$
as in Section~\ref{sec:levels}, with $y$ along $G_{r\eta}$ at
the center if this vector is nonzero. Then $|G_{rz}|$ is small.
Since $G^{\prime\prime}$ is nonsingular and $|\omega_\parallel|\gtrsim1$, $|\nabla g_0|\gtrsim1$. Solve $g_0=u$ for the variable $r$ or
$y$ with larger absolute derivative at the center. Let $\ell$ be
the other variable and $\varsigma=(\ell,z)$. The coordinates
$(\varsigma,u)$ and their inverse have bounded derivatives on a
fixed enlargement.

\begin{lemma}\label{weighted:slice}
Let $|M|\le1$ be supported in \eqref{strip}. For some $\gamma_0=\gamma_0(d)>0$
one can delete frequencies from $E_\lambda\cap Q$ at a cost
$\|S_{\rm del}\|^2\lesssim H^{-\gamma_0}$, where $S_{\rm del}$ is the
restriction operator on the deleted set with multiplier $M$.
For all remaining pairs and every subcube center, on the enlarged chart,
\begin{equation}\label{cone:keep}
 |(D_\varsigma Y)^Tq|\gtrsim |q|,\qquad
 q=\widetilde\xi'-\xi',\quad 0<|q|\le H^{\gamma_0} .
\end{equation}
\end{lemma}
\begin{proof}
Take $0<d\gamma_0<1/(8d+10)$ and $R=H^{\gamma_0}$. At $K=H$, $v=\omega$
let $P_\varsigma$ be $D_\varsigma Y$ at the chart center.
For fixed small $\eps_0>0$, delete both endpoints of each pair with
$0<|q|\le R$ and $|P_\varsigma^Tq|\le2\eps_0|q|$.
Recentering costs $O(H/\lambda)$, so
$\|D_\varsigma Y-P_\varsigma\|\le\eps_0$ on small charts, proving \eqref{cone:keep}.
For each deleted $\xi$ choose one such pair with $\xi$ first.
By \eqref{cong} and $|\nabla F|\lesssim1/N$, the difference $W=\widetilde\xi-\xi$
is determined by $q$ since $|W_d+\theta\cdot q|\lesssim R/N\le Rs=o(1)$.
In fact
\[
 W=\Y^Tq+O(|q|/N),\qquad 2\xi\cdot W=-|W|^2 .
\]
By Cauchy--Schwarz over $O(R^{d-1})$ choices we may fix $q$
and omit $R^{d-1}$. Write $S b=\sum_\xi b_\xi e(\xi\cdot x)$ on this
slice and $e_W=W/|W|$. By the choice of $q$ and
$H/\lambda\le s$, on shrinking the chart we have
\[
 |(D_\varsigma x)^Te_W|\lesssim\eps_0,\qquad
 |\omega\cdot e_W|+|\xi_*/\lambda-\omega|\lesssim s
\]
on its enlargement for every occupied $\xi_*$.

Write $e_y=(E(1,0),0)$, $n_\Sigma=(-\nabla G,1)/(1+|\nabla G|^2)^{1/2}$
and $\rho=e_W\cdot n_\Sigma$. At fixed $|u|\le Cs$,
\begin{equation}\label{weighted:pair}
 \int_{|\rho|\le t}|S b|^2\dd\ell\dd z\lesssim t\sqrt H\,\|b\|_2^2
 \qquad(0<t\le1).
\end{equation}
For $t\ge\eps_0$ fix $\ell$. Since $G_{rz}$ is small, $D_zx$ is close to
the horizontal $z$ inclusion. The angle bounds above make it nearly
orthogonal to both $e_W$ and $\xi_*/\lambda$, so \Lemref{slice}
applies. For $|\rho|\le t<\eps_0$, the vertical, $z$ and $\omega$ components
of $e_W$ are small, so $e_W$ is close to $\pm e_y$.
Take the chart errors $\le\eps_0$. The level tangent
$(g_0)_y\partial_r-g_1\partial_y$ paired with $e_W\cdot\dd x$ gives
$|g_1|\lesssim\eps_0+s$ since $x_r=\omega-u\nu$.
Thus $|G_{ry}|\gtrsim1$, $\ell=r$, and at fixed $u,z$,
\[
 y_r=g_1/G_{ry},\qquad
 \partial_r\rho=-(e_W\cdot e_y)G_{ry}+O(\eps_0+s),\qquad
 |\partial_r\rho|\gtrsim1 .
\]
On a small enlarged box we may therefore fix $\rho$ instead
of $\ell$. The $z$ block stays the identity and $e_W,\xi_*/\lambda$
are close to the $y,r$ axes, so \eqref{z:hyper} integrated over
$[-t,t]$ proves \eqref{weighted:pair}.

Set $\delta=H^{-1/(8d+10)}$. Integrating \eqref{weighted:pair} in $u$
costs $O(ts\sqrt H)=O(t\sqrt a)$. If $\sqrt a\le\delta$, take $t=1$.
Otherwise
\[
 T>\sqrt H\,\delta>H^{\kappa_1},\qquad sT^2=aT>\sqrt H\,\delta^3\to\infty .
\]
Thus only $g_1$ can be active in \eqref{strip}, so $|g_1|\gtrsim a$
on $\supp M$. Discard $|\rho|\le\delta/\sqrt a$ at cost $O(\delta)$.
For a nonzero difference $\zeta$ on the slice put $v_\zeta=\zeta/|\zeta|$,
$\Phi=v_\zeta\cdot x$. By the slice and sphere
equations, $v_\zeta\perp e_W$ and $|v_\zeta\cdot x_r|\lesssim s$ in the
original coordinates. Since $x_r$ differs from $g_1\partial_u x$ by a combination of
the columns of $D_\varsigma x$, expansion along $v_\zeta$ gives
\[
 |g_1\rho|\approx|\det[D_\varsigma x,x_r,e_W]|
 \lesssim |\nabla_\varsigma\Phi|+s .
\]
Majorize the remaining integral by a smooth cutoff supported where
$|g_1|\ge ca/2$, $|\rho|\ge\delta/(2\sqrt a)$, at fixed $u$.
Then $|\nabla_\varsigma\Phi|\gtrsim\delta\sqrt a\ge\delta^2$.
Order $l$ derivatives of the cutoff and of
$\nabla_\varsigma\Phi/|\nabla_\varsigma\Phi|^2$ cost $O_l(\delta^{-2l})$
and $O_l(\delta^{-2l-2})$, respectively. Integrating by parts $d+1$
times and using Schur on $\Z^d$ costs at most
$s(1+\sum_{\zeta\ne0}(|\zeta|\delta^4)^{-d-1})\lesssim\delta$.
Here $s\lesssim H^{-1/2}=\delta^{4d+5}$. Restoring the factor
$R^{d-1}$ gives $\|S_{\rm del}\|^2\lesssim R^{d-1}\delta\le H^{-\gamma_0}$.
\end{proof}

\section{Proof of \Propref{reduce}}\label{sec:bands}

\subsection{Choice of diameter}\label{sec:diameter}
Integration by parts on scale $1/T$ requires $|g_i|T^{-i}\lesssim s$.
For $sT^k\gtrsim1$ only the first $k$ derivatives need cutoffs.
Take $0\le\chi_0\le1$ smooth and even, one on $[-1,1]$ and zero outside $[-2,2]$.
For $d\ge4$ evaluate \eqref{jets} at $\xi/\lambda$ and put
\[
 v_H=(g_0^2+H^2/\lambda^2)^{1/2},\qquad
 B_H=\chi_0((H^kv_H^{k+1})^{-1})\prod_{i=1}^k\chi_0(g_i/(H^iv_H^{i+1})).
\]
Since $Hv_H^2\ge H^3/\lambda^2$, $B_H=1$ for $H\ge C\lambda^{2/3}$.
In $1=B_1+\sum_{H=2,4,\ldots}(B_H-B_{H/2})$ split each term smoothly
at the least dyadic $s_0\ge H/\lambda$ into $|g_0|\le2s_0$ ($s=s_0$)
and $\pm g_0\approx s=2^j s_0$, $j\ge1$. Writing $T=Hs$, we have on the support of either product
\begin{equation}\label{band:jet}
 v_H\approx v_{H/2}\approx s,\qquad sT^k\gtrsim1,\qquad
 |g_i|\lesssim_i sT^i\quad(i\ge0).
\end{equation}
Indeed the first cutoff gives
$sT^k=T^{k+1}/H\gtrsim1$, so $T\gtrsim H^\kappa$ and
smoothness gives the bounds for $i>k$. If $sT^k$ exceeds a large
constant, the first cutoffs at both diameters equal one. For their
products to differ we must then have $1\gtrsim |g_j|\gtrsim sT^j$
for some $1\le j\le k$. Otherwise $T\approx H^\kappa$. In either
case $a=T^2/H\lesssim1$, and for $T>H^{\kappa_1}$ only the first
case is possible. This gives \eqref{par}--\eqref{strip} for large $H$.
For $d=2,3$ use just $H=\lambda^{2/3}$, $s_0=s=T^{-1}=\lambda^{-1/3}$
and $|g_0|\le2s$, $\pm g_0\ge s$.

\subsection{Almost orthogonality}
Let $U_Q$ be $\mathcal R$ restricted to one band and a grid cube of
diameter $H$. Use $D_*=D(H,T)$ for large $H$ in $d\ge4$ and
$D_*=\sup_Q D_Q(\text{chart})$ otherwise. For shell points $\xi_Q,\xi_{Q'}$
and $L=|\xi_Q-\xi_{Q'}|$ we prove
\begin{equation}\label{appalmost}
 \|U_{Q'}^*U_Q\|\lesssim_A D_*(1+L/H)^{-A}.
\end{equation}
Write $\xi=\xi_Q+Hz$, $\eta=\xi_{Q'}+Hz'$, $\gamma=\xi-\eta$,
$\varphi=\gamma\cdot x$, $g_i^\xi=g_i(w,\xi/\lambda)$ and similarly for $\eta$.
Localize the product amplitude $m$ smoothly on enlarged unit boxes in
$z,z'$. Positive box derivatives of the jets are $O(H/\lambda)$ even
after spatial differentiation. Thus all box derivatives of $m$ are
bounded. Replacing a direction by the center direction changes $g_0$
by $O(s)$ and $T^{-i}g_i$ by $O(s/T^i)=o(s)$ for $i\ge1$. Hence
in $d\ge4$ the spatial supports over the enlarged boxes lie in fixed
sets of the form \eqref{strip}, with relaxed constants.

For $L\gg H$ and $|(\xi_Q-\xi_{Q'})_\perp|\le L/2$ take
$V=s\partial_e$ along the horizontal center difference (unit direction $e$),
$P=V\varphi$. Then $|P|\gtrsim sL$ by the small slope of $G$. In the other case with $L\gg H$,
$|\gamma_\perp|\gtrsim L$, excluding the lowest band since
$L\lesssim\lambda s_0+\|\nabla G\|_\infty L$. On either signed band use
\[
 V=T^{-1}X_{(\xi+\eta)/\lambda},\qquad
 P=-\gamma_\perp(g_0^\xi+g_0^\eta)/T,\qquad
 V\varphi-P=(|\xi|^2-|\eta|^2)/(\lambda T).
\]
On a signed band the two normal components have the same sign
and modulus $\gtrsim s$, so $|P|\gtrsim L/H$.
In this case, for $d\ge4$ we have $L\lesssim\lambda s$ and hence
$TV=2X_{\xi/\lambda}+O(s)\cdot\nabla_w$. It follows that
$(TV)^lg_i^\xi=2^lg_{i+l}^\xi+O_l(s)$, with all positive order
box derivatives $O_l(s)$. Applying \eqref{band:jet} to the cutoffs
and to $(g_0^\xi+g_0^\eta)/s$ gives, in both cases, on $\supp m$,
\[
 |\partial_{z,z'}^\alpha V^l m|+(L/H)|\partial_{z,z'}^\alpha V^l(P^{-1})|
 \lesssim_{\alpha,l}1 .
\]
In dimensions two and three the same bounds follow directly from
$T^{-1}=s$ and $|g_0^\xi+g_0^\eta|\gtrsim s$ in the vertical case.
We need $V\varphi=P$ only on the shell, where it follows in the
vertical case from $|\xi|=|\eta|$. We apply
$m\mapsto-V(m/(2\pi iP))$ there $A$ times (zero times for $L\lesssim H$)
and expand the resulting amplitude in a Fourier series on the full
boxes, extending by zero off the cutoff support. By the derivative bounds, the coefficient at
$k,l\in\Z^d$ is $O_{A,M}((1+L/H)^{-A}(1+|k|+|l|)^{-M})$. Each character modulates
the inputs. On the common spatial support Cauchy--Schwarz costs
$\sqrt{D_*}$ per input, giving \eqref{appalmost}
for $M>2d$. Schur with $A>d$ costs $O(\sqrt{D_*})$ per band since
$\#\{Q':L\le2^jH\}\lesssim2^{jd}$. Bounded $H$ gives $O(1)$ frequencies
per cube and $O(1)$ bands, which finishes the reduction.

\subsection{Dimensions two and three}
A circle in $\R^3$ contains $O_\delta(R^\delta)$ lattice points
in any ball of radius $2R$, $R\ge1$. Indeed three such points have
triangle area $\ge1/2$ by integrality and hence circumradius $\le32R^3$.
Apply \cite[Lemma~4, $k=1$, arXiv version]{HZ} with exponent $\delta/3$
or use packing for radius $\le1$.

For any origin-symmetric convex body $B$ and full lattice $\Lambda$,
\begin{equation}\label{lat:count}
 \#(B\cap\Lambda)\ge |B/2|/\operatorname{covol}(\Lambda)
\end{equation}
by averaging translates of $B/2$ over a fundamental cell of volume
$\operatorname{covol}(\Lambda)$ and subtracting one point. For $d=3$, $\xi\in E_\lambda$, $1\le R\le H$, apply
\eqref{lat:count} to the cylinder about $\R\xi$ of radius $CR^{-1/6}$
and half-length $CR^{1/3}$. Its volume is $2\pi C^3$, so for large
$C$ it contains $0\ne p\in\Z^3$. For $x=\eta-\xi$, $\eta\in E_\lambda$,
$|x|\le2R$, use $2\xi\cdot x=-|x|^2$ to get
\[
 |p\cdot x|\lesssim R^{-1/6}R+R^{1/3}R^2/\lambda\lesssim R^{5/6}
 \qquad(R\le\lambda^{2/3}).
\]
Each integer level cuts the sphere in a circle, a point or the empty set.
Thus the number of points at distance $\approx R$ from $\xi$ is
$O_\delta(R^{5/6+\delta})$ in dimension three and $O_\delta(R^\delta)$
in dimension two. With a smooth majorant of the chart, stationary
phase bounds each Gram entry at scale $R$ by $O(R^{-(d-1)/2})$
for either signature. The absolute row sums at this scale are
$O_\delta(R^{-1/6+\delta})$ for $d=3$ and $O_\delta(R^{-1/2+\delta})$
for $d=2$. Sum dyadically with $\delta<1/6$ to get $D_*\lesssim1$
in \eqref{appalmost}.\hfill$\square$

\section{Proof of \Propref{slowT}}\label{sec:zpower}

Fixing $r,g_0$ in \eqref{psi} leaves $d-3$ variables and costs
$O(s)$ upon integration. Since $sH=T$, a saving of a fixed power
over $H$ on these sections suffices for small $\kappa_1$.
Let $X:\mathcal I\to\R^d$ be smooth on an enlarged box of dimension
$n_0=d-3$. For a unit vector $v$ put
\[
 \mathcal N_{v,z}=v^\perp\cap\ker DX(z)^T,\qquad
 \mathcal B_z(u)=D^2_z(u\cdot X(z)).
\]
\begin{lemma}\label{prop:zpower}
Let $\lambda v\in E_\lambda$. Suppose that throughout $\mathcal I$
\begin{equation}\label{z:hyp}
 |\pi_{v^\perp}DX(z)y|\ge c|y|\quad(y\in\R^{n_0}),\qquad
 \max_{\substack{u\in\mathcal N_{v,z}\\|u|=1}}|\det\mathcal B_z(u)|\ge c>0 .
\end{equation}
Then for some $\eta_*=\eta_*(d)>0$ and all $H\ge2$ with $\lambda\ge H^{2-\eta_*}$,
\begin{equation}\label{z:res}
 \int_{\mathcal I}\bigg|\sum_{\xi\in E_\lambda\cap\overline B(\lambda v,H)}
 b_\xi e(\xi\cdot X(z))\bigg|^2\dd z
 \lesssim H^{1-\eta_*}\sum_\xi|b_\xi|^2 .
\end{equation}
The constant may depend on $c$, the box and finitely many derivatives of $X$.
\end{lemma}
By \eqref{z:hyp} the determinant on the plane $\mathcal N_{v,z}$
is a nonzero homogeneous polynomial of degree $n_0$. We use induction on
the cap size near at most $n_0$ lines in this plane and stationary phase
followed by lattice differencing elsewhere.
\subsection{Simultaneous differencing}
The interior stationary phase calculation below couples the lattice
variables. We difference them together so that the power saving in
\eqref{z:weyl} grows linearly with the number $b$ of variables.
For large $K$ and integers $b\ge1$, $r\ge2$ set $\sigma=\sigma_r=1/(2r+3)$ and
$h=K^{-2\sigma}$. Let $\Psi$ be real on a box of side $O(h)$ about
$x^0\in\R^b$, with $|D^j\Psi|\lesssim_j K^{\sigma/2}$ for $j\ge r+2$.
Suppose for real $d_i$ that
\begin{equation}\label{z:tensor}
 K^{-\sigma/2}\le |d_i|\le K^{\sigma/2},\qquad
 d_i^{-1}\partial_i\partial_{j_1}\cdots\partial_{j_r}\Psi(x^0)
 =\mathbf1_{\{j_1=\cdots=j_r=i\}}+o(1).
\end{equation}
On any rectangular grid of spacings $h/M_i$, $M_i\ge K^{4\sigma}$,
for $a$ compactly supported in the box and uniformly smooth in $y=(x-x^0)/h$,
\begin{equation}\label{z:weyl}
 \left|\sum_x a(x)e(K\Psi(x))\right|
 \lesssim_{b,r} K^{-\gamma b}\prod_iM_i,\qquad
 \gamma=\gamma_r=\frac{\sigma}{16r\,2^r}.
\end{equation}
Extend the weight by zero. Write $\mathbb E$ for sums over bounded
parts of the grid or its difference lattice, divided by $\prod_i M_i$
per vector. For shifts $u_1,\ldots,u_r$ put
$G_i=d_i^{-1}D^r\partial_i\Psi(x^0)[u_1,\ldots,u_r]$.
The order $r+1$ Taylor remainder of $K\Psi(x^0+hy)$ is
$O_{C^m}(K^{1+\sigma/2}h^{r+2})=O_{C^m}(K^{-\sigma/2})$.
Write $P$ for the Taylor polynomial, $w(y)=a(x^0+hy)e(K\Psi(x^0+hy)-P(y))$. With $\Delta_v w=w(\cdot+v)\overline w$ and
$w_u=\Delta_{u_r}\cdots\Delta_{u_1}w$, expanding squares and applying
Cauchy--Schwarz in earlier shifts leaves the $r$-fold additive difference
of $P$. Its linear coefficients are $Kh^{r+1}d_iG_i=K^\sigma d_iG_i$, so
\begin{equation}\label{z:diff}
 |\mathbb E_y we(P)|^{2^r}\lesssim
 \mathbb E_u\left|\mathbb E_y w_u(y)e\left(K^\sigma\sum_i d_iG_i y_i\right)\right|.
\end{equation}
If $|G_i|>K^{-\sigma/3}$, then $K^{\sigma/6}<|K^\sigma d_iG_i|
\lesssim K^{3\sigma/2}=o(M_i)$. Poisson summation in
$y_i$ gives arbitrary decay. Thicken the remaining shifts by disjoint
grid cells. There $\max_i|G_i|\le t=2K^{-\sigma/3}$ since $DG_i=O(1)$.

Fix $u_j-u_1$ for $j>1$. In $x=u_1$ the polynomials $G_i$ have
bounded coefficients and top parts tending to $x_i^r$.
The products $x^\delta\prod_i G_i^{\alpha_i}$,
$0\le\delta_i<r$, $|\delta|+r|\alpha|\le4rb$, form a uniformly conditioned
basis through degree $4rb$ since the diagonal degree blocks tend to
the identity by \eqref{z:tensor}. The elements with $|\alpha|<b$
number at most $r^b\binom{2b-1}{b}<(4r+1)^b$. The latter is the
dimension of the space of polynomials of degree at most $4r$ in
each variable. We may therefore choose a nonzero $Q$ in this space
whose basis expansion uses only $|\alpha|\ge b$. Normalize its
largest monomial coefficient in modulus to one. On a fixed box,
\[
 \max_i|G_i|\le t\ \Longrightarrow\ |Q|\lesssim t^b,\qquad
 \int |Q|^{-1/(5r)}\lesssim1 .
\]
For a polynomial $p$ of degree $\le4r$ interpolate on $\{|p|\le s\}$
at $4r+1$ points separated by a fixed fraction of its measure.
For any nonzero coefficient $c$ this gives measure $\lesssim(s/|c|)^{1/(4r)}$,
hence $\int|p|^{-1/(5r)}\lesssim|c|^{-1/(5r)}$. Apply this successively
in each variable, taking the coefficient of the corresponding power
in the chosen monomial. Each successive coefficient is nonzero almost everywhere.
Integrating $1\lesssim t^{b/(5r)}|Q|^{-1/(5r)}$ on the exceptional
set and undoing the change of variables of Jacobian one bounds its
proportion by $O(K^{-\sigma b/(15r)})$. Taking the $2^r$th root
in \eqref{z:diff} proves \eqref{z:weyl}.

\subsection{A lattice direction}
We need a small lattice step for \eqref{z:weyl}. Its component along
$v$ must also be large enough for the high derivative of the phase
to survive. For $q\in\R^d$ write $q_v=q\cdot v$ and
$q_{v^\perp}=\pi_{v^\perp}q$. For $N\ge K^{1/2}$ set
$\Lambda=\{(q_v/N,q_{v^\perp}):q\in\Z^d\}$.
For large $K$ choose an integer $2\le r\le R_d$ ($R_d$ depends only
on $d$) and $w\in\Z^d$ so that for $B=K^{\gamma_r/(20d)}$,
\begin{equation}\label{z:dir}
 (w_v/N,w_{v^\perp})=D_w(\vartheta,\beta),\qquad
 |(\vartheta,\beta)|=1,\qquad 0<D_w\le K^{-6\sigma_r},\qquad
 |\vartheta|\ge B^{-1/(8r)} .
\end{equation}
Starting at $\tau_0=1/(4d)$ choose integers $r_j\ge2$ and $\tau_{j+1}>0$
for $0\le j<d$ so that
\[
 12\sigma_{r_j}<\tau_j,\qquad
 d\tau_{j+1}<\min(\tau_j/2,\gamma_{r_j}/(160dr_j)),\qquad R_d=\max_j r_j .
\]
By \eqref{lat:count}, $\#(\Lambda\cap B(0,K^{-\tau_j}))\gtrsim NK^{-d\tau_j}$
since $\operatorname{covol}(\Lambda)=1/N$. The $d+1$ nested spans
are nonzero, so two consecutive spans coincide.
For the corresponding $j$ let $M$ be the largest first coordinate of
a unit vector in the common span. Packing integer preimages in
$|q_v|\le NM$, $|q_{v^\perp}|\le1$ gives $1+NM\gtrsim NK^{-d\tau_{j+1}}$.
In particular $M\gtrsim K^{-d\tau_{j+1}}$. Round the coefficients
of $K^{-\tau_j/2}$ times a maximizer in a basis chosen from the
smaller ball. The error is at most $(d/2)K^{-\tau_j}=o(MK^{-\tau_j/2})$,
regardless of the angles of the basis. Thus $D_w\approx K^{-\tau_j/2}$
and $|\vartheta|\gtrsim M$. The choices of $\tau_j,\tau_{j+1}$ give \eqref{z:dir}.

\subsection{Separated frequency supports}
Take $v_d\gtrsim1$ by signed permutation. With $r,B$ from
\eqref{z:dir}, $\gamma=\gamma_r$ and $\sigma=\sigma_r$, set
\[
 \rho_*=\gamma_{R_d}/(200d),\qquad c_0=1/(10d),\qquad
 \eta_*=c_0\rho_*/4 .
\]
For $K\le H$ we have $N\ge K^{1-\eta_*}\ge K^{1-\rho_*}$.
Since $\gamma_r$ decreases with $r$, we have $K^{\rho_*}\le B^{1/10}$
and $B^2=o(K^{\sigma/2})$. Let $S_i$, $i=1,2$, be $A_0$ restricted
to the shell at $\xi_c=\lambda v$, $x=X(z)$, with smooth cutoffs
on a small chart and in $p/K\in U_i$ for fixed compact $U_i$.
Assume the rank bound in \eqref{z:hyp} and, on a slight enlargement,
\begin{equation}\label{z:good}
 \mathcal D_z(u):=|DX(z)^Tu|+|\det\mathcal B_z(u)|,\qquad
 \mathcal D_z(\Y^T(\zeta_1-\zeta_2))\ge c>0\quad(\zeta_i\in U_i).
\end{equation}
We prove
\begin{equation}\label{z:sep}
 \|S_1^*S_2\|\lesssim K^{1-\rho_*}.
\end{equation}

\paragraph{\emph{Short differences.}}
We average over $NB$ times but use \eqref{prod} only within
blocks of $\lfloor N\rfloor$ consecutive integers. Write $A_{i,n}$ for
\eqref{An} with the cutoffs of $S_i$, and $\mathcal K_j^{(i)}=A_{i,n}A_{i,n-j}^*$.
Let $\Pi$ be the coordinate projection onto $p=\xi'-\xi_c'$ for shell points in the cap.
By \eqref{cong}, $A_{i,n}\Pi=S_i$ for every $n$, with inputs extended
by zero. Averaging on one block and expanding the square gives
\begin{equation}\label{z:crude}
 \|S_i\|^2\lesssim \frac1N\sum_{|j|\le N}\|\mathcal K_j^{(i)}\|
 \lesssim \frac{K^2}N+K\log(2K)\lesssim KB^{1/10}.
\end{equation}
Indeed $|\Y DX(z)y|\gtrsim|y|$ by the rank bound. The smooth case of
\Lemref{products} with $P=\Y DX(z_*)$, $c=2$ gives
$\|\mathcal K_j^{(i)}\|\lesssim K^2/(1+K|j|/N)$ on a small chart about $z_*$,
and $K/N\le B^{1/10}$.

Take a fixed nonnegative $\varphi\in C_c^\infty((0,1))$ of integral one.
To keep the time weights smooth for differencing, put
\[
 N_1=NB,\qquad N_0=NB^{1/4},\qquad
 c_n=\frac{\varphi(n/N_1)}{\sum_k\varphi(k/N_1)},\qquad
 \bar A_i=\sum_n c_n A_{i,n}.
\]
The denominator is comparable to $N_1$. Since $\sum_n c_n=1$,
\[
 S_iS_i^*=\bar A_i\Pi\bar A_i^*\le\bar A_i\bar A_i^*=R_i+L_i,
\]
where $R_i$ uses the factor $\chi_0((n-n')/N_0)$ of
Section~\ref{sec:diameter}. Both sums are self-adjoint by evenness.
For a block $I$ put $T_I(u)=\sum_{n\in I}c_n e(un)A_{i,n}$.
Each difference occurs at most $N$ times in $I^2$, so uniformly in $u$,
\[
 \|T_I(u)\|^2\lesssim \frac N{N_1^2}\sum_{|j|\le N}\|\mathcal K_j^{(i)}\|
 \lesssim (N/N_1)^2 KB^{1/10}
\]
by \eqref{z:crude}. Only $O((N_1/N)(N_0/N))$ pairs $I,I'$ meet
$|n-n'|\le2N_0$. Fourier inversion expresses their individual
contributions as
$\int\widehat\chi_0(u)T_I(u/N_0)T_{I'}(u/N_0)^*\dd u$. Hence
\begin{equation}\label{z:rem}
 \|R_i\|\lesssim \frac{N_1 N_0}{N^2}\Big(\frac N{N_1}\Big)^2 KB^{1/10}
 = KB^{-13/20}\le KB^{-1/2}.
\end{equation}

\paragraph{\emph{Long differences.}}
Summing $c_nc_{n-j}$ gives the coefficient of $\mathcal K_j^{(i)}$ in $L_i$ as
\begin{equation}\label{z:weights}
 N_1^{-1}w_{N_1}(j/N_1)(1-\chi_0(j/N_0)),\qquad
 w_{N_1}(u)=\frac{N_1\sum_n c_n\varphi(n/N_1-u)}{\sum_k\varphi(k/N_1)} .
\end{equation}
Thus $\supp w_{N_1}\subset[-1,1]$ and $\|w_{N_1}\|_{C^l}\lesssim_l1$ uniformly in $N_1$.
Use a smooth dyadic partition $|j|/N\approx L$ in $L_i$,
$B^{1/4}\lesssim L\lesssim B$. Put $q=(-\ell,j)$ and
$\Delta X=X(z)-X(z')$. The phase in \eqref{poisson} is
$(\xi-\lambda v)\cdot(q+\Delta X)$ on the graph. For $|q_{v^\perp}|\gg L$ its
$p/K$ gradient has size $\gtrsim K|q_{v^\perp}|$ since
$|\Y q|=|\ell+j\theta|\approx |q_{v^\perp}|$. Integration by parts gives
$O_M(K^{d-1}(K|q_{v^\perp}|)^{-M})$, summable in $\ell$ uniformly in $j$
for $M>d$. The time weights have bounded $\ell^1$ norm.
For $|q_{v^\perp}|\lesssim L$ (smooth cutoff) put
\[
 t=q_v/(NL),\quad u=q_{v^\perp}/L,\quad y=u/t,\quad
 \epsilon=\operatorname{sgn}t,\quad W=q+\Delta X .
\]
Then $|t|\approx1$ since $j=NLtv_d+Lu_d$. At a critical point
$W$ is normal to the sphere. The condition $\xi\cdot v>0$
selects $\xi=\epsilon\lambda W/|W|$, so the critical value divided
by $K$ is
\begin{equation}\label{z:phase}
 N(\epsilon|W|-W_v)
 =\frac{N|W_{v^\perp}|^2}{\epsilon|W|+W_v}
 =\frac{L|u|^2}{2t}+J,\qquad J=y\cdot \Delta X+O_{C^m}(L^{-1}+N^{-1}).
\end{equation}
Indeed $W_{v^\perp}=Lu+(\Delta X)_{v^\perp}$ and the denominator divided by $NL$ is
$2t+O_{C^m}((NL)^{-1}+N^{-2})$ in $(t,u,z,z')$, with $L\lesssim N$.
In \eqref{poisson} we have $V/L=\Y u+\Y \Delta X/L$ and
$(j+\mathfrak t-\mathfrak t')/(NL)=tv_d+u_d/N+(\mathfrak t-\mathfrak t')/(NL)$.
Thus the phase divided by $KL$ has bounded derivatives in $(\zeta,t,u,z,z')$
and uniformly definite $\zeta$-Hessian by \eqref{hess:q}.
Stationary phase at $KL$ thus gives a smooth amplitude times
$K^{d-1}(KL)^{-(d-1)/2}=(K/L)^{(d-1)/2}$. On its support,
\begin{equation}\label{z:pstar}
 y=(\xi-\lambda v)/K+O(L^{-1}+N^{-1})
   =\Y^T\zeta_i+O(L^{-1}+N^{-1}),\qquad \zeta_i\in U_i .
\end{equation}

\subsection{Differencing on one frequency support}
Take $m$ even with $n_0/(2m)<\gamma_{R_d}/8$. In $(L_1L_2)^{m/2}$
let edge $l$ have scale $\Lambda_l$ and use
\eqref{z:phase} with $\Delta X_l=X(z_{l-1})-X(z_l)$, $L=\Lambda_l$.
Fix $z_0,z_m$ and let $\mathcal F=\sum_{l=1}^m J_l$. Since
$N^{-1}\le B^{-1/4}$,
\[
 \mathcal F=\sum_l y_l\cdot \Delta X_l+O_{C^k}(B^{-1/4}),\qquad
 D^2_{z_lz_j}\mathcal F=\mathbf1_{\{l=j\}}\mathcal B_{z_l}(y_{l+1}-y_l)
 +O(B^{-1/4})
\]
for interior indices and every fixed $k$. If $|\nabla\mathcal F|\le c/4$
in the interior variables then $|DX(z_l)^T(y_{l+1}-y_l)|\le c/3$
for large $K$. Consecutive edges come from different supports.
Hence \eqref{z:good} and \eqref{z:pstar} bound the absolute determinant
of each diagonal block from below. Since $m$ is fixed and the
off-diagonal blocks are $O(B^{-1/4})$, the full Hessian has bounded
inverse. The uniform third derivative bound gives implicit function
charts of fixed size, also in $(t_l,u_l)_l$. On a slight enlargement
every sufficiently small gradient lies in such a chart. A bounded
number suffice by compactness of the normalized boxes. Use a smooth
partition there and integrate by parts elsewhere. On each branch
stationary phase in the $n_0(m-1)$ interior coordinates gives
$K^{-n_0(m-1)/2}$ times a smooth
amplitude with phase $K\Psi$, where
\begin{equation}\label{z:reduced}
 \Psi=\sum_l\Lambda_l|u_l|^2/(2t_l)+\mathcal J,\qquad
 \mathcal J=\mathcal F\big|_{\nabla_{z_1,\ldots,z_{m-1}}\mathcal F=0}.
\end{equation}
Implicit differentiation and \eqref{sp} give uniform bounds for all
fixed derivatives of the amplitude and $\mathcal J$ in $(t_l,u_l)_l$.

For each of the $O(NL)$ times, $|\Y q|=|\ell+j\theta|\lesssim L$
allows $O(L^{d-1})$ translates. By \eqref{z:weights} the sum
of the absolute weights is $O(NL^d/N_1)=O(L^d/B)$, uniformly in $N$. Even with the original
Poisson prefactors the cost over all edges is at most
\[
 \left(CK^{d-1}\sum_{L\lesssim B}L^d/B\right)^m
 \lesssim_m (KB)^{(d-1)m}.
\]
Given $M>0$, first choose the order of the interior expansion to leave
$O_{m,M}(K^{-M})$ after this summation. Then choose the orders in the
frequency variables to give the same error and to control the finitely
many amplitude derivatives used in the interior expansion.

It suffices to difference on one of the two supports. Indeed,
$\Y^TU_1$ and $\Y^TU_2$ are a fixed distance apart by \eqref{z:good}.
We can choose an entire parity class $I$ of edges such that
\[
 |I|=m/2,\qquad \inf_{l\in I}|\beta-\vartheta y_l|\gtrsim1 .
\]
For small $|\vartheta|$, $|\beta|^2=1-\vartheta^2$ and $|y_l|\lesssim1$
suffice. Otherwise $\beta/\vartheta$ stays at least half the separation
from one of the sets. Choose its parity in \eqref{z:pstar},
independently of the translates.

Freeze the other translates. For $l\in I$ split $\Z^d$ into cosets
of $\Z w$. On each coset with representative $q^0$ write, for $L=\Lambda_l$,
\[
 q=q^0+j'w,\quad j'\in\Z,\qquad x_l=j'D_w/L,\qquad
 (t_l,u_l)=(t^0,u^0)+x_l(\vartheta,\beta)
\]
with $(t^0,u^0)$ corresponding to $q^0$. Differentiating gives
$\partial_{x_l}y_l=(\beta-\vartheta y_l)/t_l$. Since $L\gtrsim B^{1/4}$
and $|\vartheta|\ge B^{-1/(8r)}$, the separation gives
\[
 d_l:=\partial_{x_l}^{r+1}\frac{L|u_l|^2}{2t_l}
 =\frac{(r+1)!L(-\vartheta)^{r-1}}{2t_l^r}|\beta-\vartheta y_l|^2,\qquad
 B^{1/8}\lesssim |d_l|\lesssim B .
\]
The leading sum in \eqref{z:reduced} has no mixed derivatives.
After division by $d_l$, the contribution of $\mathcal J$ to row
$l$ of \eqref{z:tensor} is $O(B^{-1/8})$. Higher derivatives
are $O_j(B)$, and $B^2=o(K^{\sigma/2})$ ensures the required size bounds.
Use a smooth partition of bounded overlap at length $h=K^{-2\sigma}$.
Each interval contains $\approx hL/D_w$ points, $hL/D_w\ge K^{4\sigma}$
by \eqref{z:dir}. Intervals meeting the support lie in
$|q_v|\lesssim NL$, $|q_{v^\perp}|\lesssim L$, so packing gives
\[
 \sum_{\text{cosets}}\ \sum_{\text{intervals meeting support}} hL/D_w
 \lesssim NL^d .
\]
After removing $1/N_1$, the weights in \eqref{z:weights} have
uniformly bounded derivatives in $x_l$. Indeed $j/(NL)=tv_d+u_d/N$,
$NL/N_1\lesssim1$, and derivatives of $\chi_0(j/N_0)$ occur only for
$NL\approx N_0$.
Apply \eqref{z:weyl} with $b=m/2$, $M_l=h\Lambda_l/D_w$ on boxes about
support points. Summing over the intervals and cosets by the packing
bound above gives a gain of $K^{-\gamma m/2}$.
Including the time weights, each edge costs
$(K/L)^{(d-1)/2}L^d/B\lesssim(KB)^{(d-1)/2}$ before this saving.
Schur on the bounded chart therefore bounds the $m$th root by
\[
 C_m(1+\log K)K^{1+n_0/(2m)-\gamma/2}B^{(d-1)/2}
 \lesssim_m K^{1-\gamma/4},
\]
since $n_0/(2m)<\gamma/8$ and $B^{(d-1)/2}\le K^{\gamma/40}$.
Applying \Lemref{alg} with the remainder bound \eqref{z:rem} and using
\eqref{z:crude}, we obtain \eqref{z:sep},
\[
 \|S_1^*S_2\|\lesssim K^{1-\gamma/4}+KB^{-1/5}
 \lesssim K^{1-\rho_*}.
\]

\subsection{Induction on the cap}
Fix $v_0=v$, a large integer $A$ and a small chart about $z_*$ with
a smooth cutoff. Remove each $\xi$ with a neighbor
$\xi+w$ in the cap satisfying, for small $c_1$,
\[
 0<|w|\le H^{c_0},\qquad |DX(z_*)^Tw|\le c_1|w|.
\]
Assign it to one such $w$. By $2\xi\cdot w=-|w|^2$ and
$|v_0\cdot w|\lesssim |w|H/\lambda$, projecting $DX$ off $\xi,w$
costs $O(c_1+H/\lambda)$ beyond projection off $v_0$ on a small chart.
Thus the rank hypothesis of \Lemref{slice} holds. Cauchy--Schwarz
over the $O(H^{dc_0})$ choices of $w$ costs $O(H^{1/2+dc_0})$
in squared norm after applying the slice estimate.
Remaining sets of diameter $\le H^{c_0}$ have squared norm $O(1)$
by integration by parts and Schur, since $|DX^Tw|>c_1|w|/2$
for each nonzero difference there.

Let $D_0(K)$ be the maximal remaining squared norm on projected
cubes of side $K$, of actual diameter $\le C_d K$ by \eqref{root}.
For $H^{c_0}/C_d<K\le H$ we show
\begin{equation}\label{z:recur}
 D_0(K)\le CA D_0(K/A)+C_A K^{1-\rho_*},\qquad C\ \text{independent of } A .
\end{equation}
On the plane $\mathcal N=\mathcal N_{v_0,z_*}$ choose orthonormal coordinates
$(x,y)$ with $|\det\mathcal B_{z_*}(1,0)|\ge c$ by \eqref{z:hyp}.
For the complex roots $\alpha_i$ of $x\mapsto\det\mathcal B_{z_*}(x,1)$, homogeneity gives
\[
 |\det\mathcal B_{z_*}(x,y)|\ge c\prod_{i=1}^{n_0}|x-\Re(\alpha_i)y|.
\]
Off the $1/A$ tubes of these lines in a fixed ball of $v_0^\perp$,
$\mathcal D_{z_*}(u)\gtrsim A^{-n_0}$. Indeed if $|DX(z_*)^Tu|\le c'A^{-n_0}$
then $\dist(u,\mathcal N)\lesssim c'A^{-n_0}$ by the rank bound. Projection
changes the determinant by $O(c'A^{-n_0})$ and each factor
is $\ge1/(2A)$ for small $c'$.

Split into children of side $K/A$. With $\Y$ evaluated at $v_0$, the images of
their centers under $\Y^T/K$ are $\gtrsim1/A$ apart. Cover the $C'_d/A$-tubes
about the lines in the fixed ball by $O_d(A)$ balls of radius $1/A$.
Thus each child has $O_d(A)$ exceptional partners, giving the first
term of \eqref{z:recur} by Schur. For large $C'_d$ all other pairs
avoid the $1/A$-tubes even on enlarged children. Recenter at one
occupied point of the parent. This changes the direction by
$O(H/\lambda)=o_A(1)$.
On shrinking the chart depending on $A$, \eqref{z:good} holds with
a constant depending on $A$. Apply \eqref{z:sep} with cutoffs equal
to one on the children and compress to their retained frequencies.

Take $A$ so $2\le C<A^{\eta_*}$.
For $K_j=HA^{-j}$ stop at the first $J$ with $C_d K_J\le H^{c_0}$. Since $K_J\approx_A H^{c_0}$ and $C^J\lesssim H^{\eta_*}$,
iteration of \eqref{z:recur} gives
\[
 D_0(H)/H\lesssim_A C^J/K_J+\sum_{j<J} C^j K_j^{-\rho_*}
 \lesssim_A H^{\eta_*}(H^{-c_0}+H^{-4\eta_*})\lesssim H^{-\eta_*}.
\]
Cover the projected cap by $O_d(1)$ cubes of side $H$. Adding back the removed
frequencies on each chart proves \Lemref{prop:zpower}.

\subsection{Application to small \texorpdfstring{$T$}{T}}\label{nullapplication}
With $\eta_*$ from \Lemref{prop:zpower}, take $\kappa_1<\eta_*/2$.
For $T\le H^{\kappa_1}$, \eqref{par} gives
$a\le H^{-1+2\kappa_1}$ and $\lambda\ge H^2/T\ge H^{2-\eta_*}$.
At fixed $r,u_0$ use
$X(z)=x(r,\psi(r,z,u_0),z)$ from \eqref{psi} and $v=\omega$.
Projection onto $\{(E(0,z),0):z\in\R^{n_0}\}\subset v^\perp$ gives the rank bound in \eqref{z:hyp}.
Since $G_{rr}=-g_1=O(a)$ on the strip and $G_{rz}$ is small,
the curvature hypothesis implies uniform invertibility of $G_{zz}$
on small enlargements. Indeed,
\[
 \det D^2_{r,y,z}G=-G_{ry}^2\det G_{zz}+O(|G_{rr}|+|G_{rz}|).
\]
For $u=(-\nabla G,1)$ we have $DX^Tu=0$, $u\cdot v=u_0$ and
$\mathcal B_z(u)=G_{zz}+O(\iota_0)$, since $|\psi_z|\lesssim\iota_0$
and $u\cdot x_y=0$ removes the $D^2\psi$ term.
With $v_*=\pi_{(\operatorname{im}DX)^\perp}v$ we have
$|v_*|\gtrsim1$ by rank, so $u-u_0v_*/|v_*|^2$ belongs to
$\mathcal N_{v,z}$ and differs from $u$ by $O(s)$. After normalization
this gives the required normal direction. Integrating \eqref{z:res}
in $r,u_0$ with bounded inverse Jacobian yields
$D_Q(\Omega)\lesssim sH^{1-\eta_*}=TH^{-\eta_*}\lesssim H^{-\eta_*/2}$.
\hfill$\square$

\section{Proof of \Propref{moderate}}\label{slowsec}
Fix $0<\alpha<\gamma_0/10$ with $\gamma_0$ from \Lemref{weighted:slice}.
Put $A=\min(1,a)$, $q_+=\max(H^2/(\lambda T),H^{-\alpha})$.
Here $T=\sqrt{aH}\ge H^{(1-\alpha)/2}>H^{\kappa_1}$ and
$sT^2=aT\ge H^{(1-3\alpha)/2}$. Since all $g_j$ are bounded,
only $j=1$ can be active in \eqref{strip}.
Use a smooth chart cutoff times cutoffs in $g_0/s,g_1/a$, giving
$0\le M\le1$ equal to one on $\Omega$ with
\[
 |g_0|\lesssim s,\qquad |g_1|\approx a\approx A\quad\text{on }\supp M.
\]
We use \eqref{bal:con} with $u=1/2$ on subcubes of diameter $K$.
Choose $b,L$ to balance $\sqrt b/L=A\sqrt L$ with $L\le A^2$,
and $K$ so that the diagonal satisfies $K/N\lesssim\sqrt{Kb}$.
Specifically, set
\[
 J=A^{-7/3},\quad K=H/J,\qquad
 b=A^8 q_+^2,\qquad L=A^2q_+^{2/3}.
\]
Here $b\ge H^{-10\alpha}$, $K\ge H^{1-7\alpha/3}$, $N\gtrsim\sqrt H$.
Substitution, using $H^2/(\lambda T)\le q_+$, gives
\[
 \sqrt K/T\approx A^{2/3},\quad K/(NT)\le A^{2/3}\sqrt b,\quad
 s\ll b\le L\le A^2,\quad b\min(K,N)\ge H^{1/3}.
\]

\subsection{Recombining subcubes}
For this step let $1\le K\le H$ and $\mathcal E\subset Q\cap E_\lambda$
be arbitrary. Fix a smooth chart multiplier $M$ with
$|\partial^l M|\lesssim_l s^{-l}$. Let $D_K$ denote the maximal
squared norm with this multiplier on the portions of $\mathcal E$
in cubes of diameter $K$. If $Ks\ge H^\eps$ for fixed $\eps>0$, then
\begin{equation}\label{s:recomb}
 \left\|M\sum_{\xi\in\mathcal E}c_\xi e(\xi\cdot x)\right\|_2^2
 \lesssim ((H/K)D_K+O_B(H^{-B}))\|c\|_2^2 .
\end{equation}
Indeed split into $O(H/K)$ slabs of width $K$ in $\xi_\perp$. Inside
one slab a difference $\zeta$ satisfies $|\zeta_\perp|\le K$. For
$|\zeta_\parallel|\ge CK$ we therefore have
\[
 |\nabla(\zeta\cdot x)|\ge|\zeta_\parallel|/2,\qquad
 \left|\int |M|^2 e(\zeta\cdot x)\dd w\right|\lesssim_l(s|\zeta_\parallel|)^{-l}
\]
by integration by parts, since the higher phase derivatives are $O_l(K)$.
Tile by grid cubes of diameter $K$. In a slab, pairs of cubes at
distance $\gg K$ therefore contribute negligibly since
$\#\mathcal E\lesssim H^d$ and $Ks\ge H^\eps$. Each cube has $O_d(1)$
remaining partners, and Cauchy--Schwarz bounds each whole block by
$D_K$. Schur's test within each slab and Cauchy--Schwarz across slabs
give \eqref{s:recomb}.

Apply \Lemref{weighted:slice} before subdividing. Since
$b^{-1}\le H^{10\alpha}<H^{\gamma_0}$, \eqref{cone:keep} holds up to $b^{-1}$.
With $Ks=T/J\ge H^{(1-\alpha)/2-7\alpha/3}$, \eqref{s:recomb} gives
\begin{equation}\label{s:reduce}
 D_Q(\Omega)\lesssim H^{-\gamma_0}+JD_K .
\end{equation}

\subsection{Estimates on one subcube}
Center at an occupied frequency and choose the cutoff in \eqref{An} equal to one on the projected subcube. We claim
\begin{equation}\label{s:section}
 \|\mathcal K_j\|\lesssim A^{-1/16}(K/T)(1+K|j|/N)^{-1/2}\qquad(|j|\le NL).
\end{equation}
Tile the $\eta$ domain by cubes of side $cL$. For large fixed $C$,
retain the full product on two cubes if some pair of points over them
satisfies $|V|\le CL$ for a translate in \eqref{poisson}. Since
$x=(Y,0)+\mathfrak t v/v_d$ and $|v-\omega|\lesssim s$, we have
$\eta=E^T((Y,0)_\parallel)+O(s)$. As $s\ll L$, each cube has
$O(1)$ partners and relevant translates. Integration by parts makes
the omitted pairs negligible since $KL\ge H^{1/3}$.

Fix $g_0=u$. At a point $(r_0,\eta_0)$ of this level in $\supp M$ write
\[
 r=r_0+(L/A)R,\qquad \eta=\eta_0+L\zeta,\qquad
 \mathcal G(R,\zeta)=(g_0(r,\eta)-u)/L .
\]
At the origin $|\partial_R\mathcal G|=|g_1|/A\approx1$ and
$|D_\zeta\mathcal G|\lesssim1$. A derivative of order $l\ge2$ of $(\mathcal G,Z/L)$
with $p$ derivatives in $R$ is $O_l(L^{l-1}A^{-p})=O_l(1)$
since $L\le A^2$. Thus for small $c$ the implicit function $R=R(\zeta)$
extends over the doubled cube in these coordinates, with bounded
derivatives and $|g_1|\gtrsim A$. In the original coordinates write
$r=\widetilde r(\eta)$ and $\widetilde Z(\eta)=Z(\widetilde r(\eta),\eta)$.
On this graph $x_r=\omega-u\nu$, so $|Z_r|\lesssim s$ and
\[
 D_\eta \widetilde Z=Z_\eta-Z_r(D_\eta g_0)/g_1
 =(P,0)+O(\|\nabla G\|_\infty+s/A).
\]
Two branches agreeing at the cube center coincide
on the doubled cube by local uniqueness. At the center, $17$ roots
in an interval of length $\ell$ give a zero of each of the first
$16$ derivatives there. Integrating successively from the bounded
seventeenth derivative gives $\sup|g_1|\lesssim\ell^{16}$.
Taking $\ell=c'A^{1/16}$ with $c'$ small bounds the number of
branches by $O(A^{-1/16})$.

For $|j|\le NL$ put $\ell_j=\max(K^{-1},|j|/N)\le L$.
Since $\partial_R(Z/L)=Z_r/A=O(s/A)$ on the graph, the chain rule gives
\[
 \ell_j^{\,l-1}\|D_\eta^l\widetilde Z\|_\infty
 \lesssim_l(\ell_j/L)^{l-1}\le1\qquad(l\ge1).
\]
Since $s/A\lesssim T^{-1}$ the slope error is small. For $|j|/N\le K^{-1}$,
\Lemref{products} at $j=0$ gives $\|A_n\|\lesssim\sqrt K$ on each graph,
hence $\|A_nA_{n'}^*\|\lesssim K$ for each pair. Otherwise repeat
the proof of the smooth case of \Lemref{products} on boxes of side
$c'\ell_j$ in the doubled cubes. The scaled derivative bounds above
apply, and the lower Lipschitz bound for $Y$ leaves $O(1)$ partners
at this finer scale. With measure $\dd\eta$ each pair of branches costs
\[
 K^{d-1}\ell_j^{d-2}(K\ell_j)^{-(d-1)/2-(d-2)/2}
 =\sqrt{K/\ell_j}.
\]
In either case the norm is $O(K(1+K|j|/N)^{-1/2})$.
The $u$ range has length $O(s)$ and the inverse Jacobian is $O(A^{-1})$.
Cauchy--Schwarz in the branch index and in $u$ therefore costs
$(A^{-1/16}s/A)^{1/2}\approx(A^{-1/16}/T)^{1/2}$ at each endpoint.
Schur's test over the cubes gives \eqref{s:section}.

To apply \eqref{bal:con} we also need the mass near
$\Gamma=Y(\supp M)$. Let $\mu$ be the pushforward of a smooth
box majorant by $\varsigma\mapsto Y(\varsigma,0)$ in \eqref{cone:keep}.
Periodize $h^{1-d}\phi(\cdot/h)$ to $\phi_h$ for nonnegative Schwartz
$\phi$ positive on the required fixed ball with $\supp\widehat\phi\subset B(0,1)$.
For $b\le h\le L$ and fixed $C$,
\[
 \mathbf1_{\Gamma_{Ch}}\lesssim_C Ah\,(\mu*\phi_h),\qquad
 \mathcal M(\Gamma_{Ch})\lesssim_C Ah
\]
on the retained frequencies. Moving from $\supp M$ to
$g_0=0$ at fixed $\varsigma$ changes $Y,g_1$ by $O(s)$.
At the resulting point $|\partial_\ell Y|\lesssim A$.
For $\ell=r$ this follows from $|y_r|\lesssim |g_1|$ and the original
bound $Y_r=O(s)$, while $A\gtrsim1$ if $\ell=y$.
A box of widths $ch/A,ch$ in $\ell,z$ maps within $O(h)$ since
$s+(h/A)^2\lesssim h$ for $s\le h\le A^2$. Its volume $\approx h^{d-2}/A$
gives the first bound. For a retained unit polynomial $f$ and any
$0<|q|\le1/h$ occurring in $|f|^2$,
\eqref{cone:keep} gives $|\widehat\mu(q)|\lesssim_l(1+|q|)^{-l}$
by parts. Sum against $|\widehat{|f|^2}|\le1$ for the second.

Apply \Lemref{bal:lemma} with $r_{\min}=b$, $R_0=\max\{2^jb:2^jb\le L,\ j\in\Z\}$,
$u=1/2$, $C_{\rm av}=CA^{2/3-1/16}$ and $\tau=\sqrt b$.
For $|j|/N\approx h$ the bound
\eqref{s:section} gives $\|\mathcal K_j\|\lesssim C_{\rm av}h^{-1/2}$ since
$\sqrt K/T\approx A^{2/3}$. The short differences satisfy
\[
 N^{-1}\sum_{|j|\le Nb}\|\mathcal K_j\|
 \lesssim A^{-1/16}(K/N+\sqrt{Kb})/T\lesssim C_{\rm av}\sqrt b .
\]
Thus at radius $t$ the short part of $\mathcal A_t\mathcal A_t^*$ costs $O(C_{\rm av}\sqrt b/t)$.
Since $R_0\approx L$, the two terms balance by
$A\sqrt L=\sqrt b/L=A^2q_+^{1/3}$.
Restoring the factor $J=A^{-7/3}$ in \eqref{s:reduce} gives
\[
 D_Q(\Omega)\lesssim H^{-c}+(1+\log(1/b))^3 A^{1/3-1/16}q_+^{1/3}
 \lesssim H^{-c}+(Aq_+)^{1/4}.
\]
Here $A^{1/48}q_+^{1/12}$ absorbs the logarithms and
$Aq_+\le HT/\lambda+H^{-\alpha}$. This proves \eqref{s:gain}.
\hfill$\square$

\section{Proof of \Propref{fi:first}}\label{sec:shgain}
For two children separated at scale $K$ we need a gain
$\sqrt{K/H}$ in the long time differences. When a higher derivative
is large we obtain it by fixing two levels. Otherwise stationarity
in an alternating product gives the same gain at each interior
vertex. We then choose the radius in \eqref{avg:def} to pay for
recombining the subcubes.
\subsection{Two levels and separated supports}
Assume \eqref{par}--\eqref{strip}, $T>H^{\kappa_1}$ and $a<H^{-\alpha}$.
Keep $\omega$ fixed as the diameter decreases. With the cutoff $\chi_0$ of Section~\ref{sec:diameter}, let $M$ be a smooth chart cutoff times
cutoffs in $g_0/s,g_1/a$ and the factor
\[
 1-\prod_{i=1}^k\chi_0\big(g_i/(c_*sT^i)\big),\qquad 0<2c_*<c_1 .
\]
Take $0\le M\le1$, one on $\Omega$, supported in \eqref{strip}
with relaxed constants. At $L=|j|/N>0$, \eqref{prod} with $c=2$
costs $O_{\!*}(K/L)$ per unit fiber mass. We seek mass $sh$
with $Ksh=\sqrt{K/H}$. Since $|y_r|=|g_1/G_{ry}|\lesssim a$ on a
$g_0$ level by \eqref{mixed}, we use transverse width $ah$. Put
\begin{equation}\label{sh:def}
 \delta_0=\kappa_1/4,\qquad U=\sqrt{aK},\qquad h=U^{-1},\qquad b=ah .
\end{equation}
Until the stopping scale assume $H^{\delta_0}<U\le T$.
Since $a=T^2/H$ and $N=\lambda/K$, we have
\begin{equation}\label{sh:scale}
 Kbh=1,\quad Kb^2=a,\quad N^{-1}\le s\le b,\quad
 Ksh=s/b=\sqrt{K/H}.
\end{equation}
Choose $0<2c<c_*$ and split the squared multiplier by
\[
 \Lambda=\prod_{i=2}^k\chi_0\big(g_i/(caU^{i-1})\big),\quad
 M_1=M\Lambda,\qquad M_2=M\sqrt{1-\Lambda^2},\qquad M^2=M_1^2+M_2^2 .
\]
On $\supp M_1$ the factors with $i\ge2$ in the definition of $M$ equal one
since $sT^i=aT^{i-1}$. Thus
\begin{equation}\label{sh:strip}
 |g_0|\lesssim s,\qquad |g_1|\approx a,\qquad
 |g_i|\lesssim_i ah^{1-i}\quad(i\ge2).
\end{equation}
For $i>k$ use $ah^{-k}=U^{k+2}/K\ge1$ by $(k+2)\delta_0>1$.
For either part allow a factor $m_0(Y)$ with $0\le m_0\le1$ and
$|\partial^l m_0|\lesssim_l a^{-l}$.

With multiplier $M_2m_0(Y)$ and $0<L=|l|/N\le1$ we have
\begin{equation}\label{act:prod}
 \|\mathcal K_l\|\ltx (s/U)K/L=\sqrt{K/H}/L .
\end{equation}
Indeed, where $M_2>0$ take the least $j\ge2$ with
$|g_j|\ge caU^{j-1}$. Since $|(g_0)_y|\gtrsim1$ and
$|g_1|\lesssim a$, minimality and $U>H^{\delta_0}$ give
\[
 |g_{j-1}|\lesssim aU^{j-2},\qquad
 |\det\partial_{(y,r)}(g_0,g_{j-1})|
 =|(g_0)_y g_j-g_1(g_{j-1})_y|\gtrsim aU^{j-1}.
\]
On each sign piece fix $g_0,g_{j-1}$. By \Lemref{geom2},
\[
 \begin{aligned}
 aU^{j-1}|\Delta r|&\lesssim|\Delta y|+|\Delta z|,\\
 |\Delta y|+|\Delta Z-P_*\Delta z|
 &\lesssim a|\Delta r|+(\iota_0+\ell_0)|\Delta z|
 \lesssim (U^{-1}+\iota_0+\ell_0)|\Delta z|.
 \end{aligned}
\]
In the last step we absorbed $O(U^{-1}|\Delta y|)$. Thus $z$
parametrizes each level injectively. The product of the two level
ranges times the inverse Jacobian is
$O(saU^{j-2}/(aU^{j-1}))=O(s/U)$. Applying \Lemref{products}
with $c=2$ between sections and Cauchy--Schwarz in both levels
gives \eqref{act:prod} after summing over the $O_\delta(H^\delta)$
pieces at each end. Only boundedness of $M_2$ is used.

For $M_1m_0(Y)$ take two smooth frequency cutoffs in $p/K$ with
bounded derivatives and supports a fixed positive distance apart.
Denote the corresponding operators in \eqref{cdef} by
$\mathcal K_j^{(\ell)}$, $\ell=1,2$. Set
\[
 W=\supp(M\cdot(m_0\circ Y)),\qquad \Gamma=Y(\supp M)\subset\T^{d-1}.
\]

\begin{lemma}\label{prop:timecolor}
Given $\eps>0$, choose an even $m\ge4$ sufficiently large,
then $C_{\rm sep},C_*$ large and the chart small. For $\ell=1,2$ let
\[
 \mathcal P_\ell=\sum_{C_{\rm sep}a<|j|/N\le R} c_j \mathcal K_j^{(\ell)},\qquad
 |c_j|\le 1/N,\qquad C_{\rm sep}a<R\le1 .
\]
For some $\sigma\ge H^{-1}$ assume at each dyadic
$C_{\rm sep}a/2\le L\le R$ that
\begin{equation}\label{tc:sparse}
 \sup_{w\in W}
 \#\{j\in\Z:L\le|j|/N<2L,\
 \dist(Y(w)-j\theta,\Gamma)\le C_*L\}\lesssim\sigma NL .
\end{equation}
Then
\begin{equation}\label{tc:word}
 \|(\mathcal P_1\mathcal P_2)^{m/2}\|^{1/m}
 \lesssim_\eps H^\eps\sigma\sqrt{K/H}.
\end{equation}
\end{lemma}
Only the two end factors are estimated by size. Taking the $m$th root
makes their contribution to the exponent of $H$ arbitrarily small.
\subsection{Localization of the product}\label{sec:chains}
Put $n_0=d-3$, $B=H^\delta$, $0<\delta<\delta_0/2$.
The integer $m$ is fixed and $\delta$ can be arbitrarily small.
Fix the outer points $w_0,w_m$ in the product kernel. On edge $i$
between $w_{i-1},w_i$ fix a dyadic $L_i\le |j_i|/N<2L_i$.
For one edge omit $i$ and set $\mu=(j+\mathfrak t-\mathfrak t')/N$ and take $V$
as in \eqref{poisson}. Then $|\mu|\approx L$ and
$KL\gtrsim aK=U^2>H^{2\delta_0}$. Stationary phase at $KL$ gives
\begin{equation}\label{tr:vel}
 (K/L)^{1+n_0/2}e(K\Phi)c,\quad
 \Phi=V\cdot\zeta+\mu F_K(\zeta),\quad V=-\mu\nabla F_K(\zeta),\quad
 \Phi_Z=-\Phi_{Z'}=\mathbf F:=(\zeta,F_K(\zeta)).
\end{equation}
The definiteness of $F_K''$ gives a unique
critical point on the graph whenever the gradient is sufficiently
small on the cutoff support. The amplitude $c$ and $\mathbf F$ are uniformly
smooth in $(V/L,\mu/L)$ on slightly enlarged supports, still separated
in $\zeta$. Insert a smooth cutoff in $V/L$ equal to one on a large
fixed ball. Only $O(1)$ translates per time remain. Integration by parts
controls the complement. The tails and stationary phase errors are
negligible since $\sum_j|c_j|\lesssim1$.

\paragraph{\emph{Stationarity at a vertex.}}
At each interior vertex use a smooth partition of bounded overlap into
boxes of widths $(ch,cb,cb)$ in $(r,y,z)$ with $c$ small. A label
is a box intersected with $\supp(M_1\cdot(m_0\circ Y))$. Choose a point
of each nonempty label and group whole labels according to the sign
piece of Section~\ref{sec:levels} containing this point, with
$\ell_0=B^{-1}$. In particular no sign indicator enters the integral.
Fix one of the $O_\delta(B)$ groups per vertex.
For two configurations in these groups put $d_i=|\Delta z_i|$,
$e_i=|\Delta r_i|$. We claim that, for arbitrarily small $\gamma>0$,
\begin{equation}\label{tr:Z}
 |\Delta Z_i-P_*\Delta z_i|+|\Delta y_i|
 \lesssim ae_i+b+\gamma d_i .
\end{equation}
At the chosen points this follows from \eqref{comparison} and
$|\Delta g_0|\lesssim s\le b$. On an enlarged box Taylor's formula
in $r$ and \eqref{sh:strip} give $|g_0|\lesssim b$ and $|g_1|\lesssim a$,
using $ah=b$ and $h^k\le a$ for the remainders. Varying $\eta=(y,z)$
costs $O(b)$. Thus $|Z_r|\lesssim b$, so passing from the chosen point
to any point in its box changes $Z$ by $O(b)$ and $r$ by $O(h)$.

In a box centered at $(r_0,\eta_0)$ use scaled coordinates
$\widetilde r=(r-r_0)/h$, $(\eta-\eta_0)/b$. Replace $\widetilde r$ by $u=g_0/b$.
The same Taylor argument applied to $g_l$ gives
$\partial_{\widetilde r}^l u=g_l/(aU^{l-1})=O_l(1)$ for $l\ge1$. Derivatives
involving a scaled transverse variable are bounded by smoothness. The first
derivative $g_1/a$ is bounded away from zero on the enlarged box
for small $c$, by its value at the chosen point and the bounds for
the scaled second derivatives. The inverse has bounded scaled derivatives.
Let $\mathcal D=b\,\partial_\eta|_u$. With $(g_0)_\eta$ and $Z_\eta$
taken at fixed $r$, we have
\[
 \mathcal D r=-b(g_0)_\eta/g_1=O(h),\quad
 \mathcal D Z=bZ_\eta+O(hs),\quad \mathcal D^l Z=O_l(bh)\quad(l\ge2).
\]
By \eqref{coords:w}--\eqref{coords:Z}, $Z_r$ is constant on a level, of size
$O(s)$ on the support. Each positive order $\mathcal D$ derivative of $Z_\eta$
costs $O(h)$. The scaled Jacobian and cutoffs have bounded $\mathcal D$ derivatives.
For $i\ge1$ this follows for $g_i/(aU^{i-1})$ from
$h^l|g_{i+l}|\lesssim_l aU^{i-1}$ on the box and $b\le a$ for
transverse derivatives. Use $U\le T$ for the other jet cutoffs and
$|\mathcal D Y|\lesssim b$ for $m_0$. The cutoff in $g_0/s$ is constant on the level.

Write $\Xi=K\sum_i\Phi_i$, let $\mathcal D_i$ act at vertex $i$, and denote by
$\mathcal D^l$ any $l$ such derivatives. The two phases incident at $i$
give opposite signs in the first derivative, so
\[
 \mathcal D_i\Xi=Kb Z_\eta(w_i)^T(\mathbf F_{i+1}-\mathbf F_i)+O(1),\quad
 |\mathcal D^l\mathcal D_i\Xi|\lesssim_l Kb(h+\max_j b/L_j)\lesssim_l1\quad(l\ge1).
\]
The $O(hs)$ error costs $O(Khs)=O(1)$. In higher derivatives
a term with one ambient derivative of $\Phi_i$ costs $O(Kbh)=O(1)$.
For $p\ge2$ ambient derivatives the cost is bounded by a constant times
\[
 K b^p L_i^{1-p}=\frac a{L_i}\left(\frac b{L_i}\right)^{p-2}\lesssim 1 .
\]
This also covers mixed derivatives at adjacent vertices. Retain a
list of labels, signed times and translates if there are points
in the joint support satisfying simultaneously
\begin{equation}\label{tr:matching}
 |Z_\eta(w_i)^T(\mathbf F_{i+1}-\mathbf F_i)|\le CBh\quad(1\le i<m).
\end{equation}
Call such a configuration a witness. Without a witness, the scaled transverse gradient is $\gtrsim B$
throughout the support since $Kb=1/h$. At fixed levels
we integrate by parts with
\[
 \frac{\nabla\Xi\cdot\nabla}{2\pi i|\nabla\Xi|^2}.
\]
The derivative bounds above give $O_M(B^{-M})$ for every $M$.
For fixed $m$ the number of boxes and the kernel prefactors grow at
most polynomially in $H$, and the absolute time weights have bounded
sum. Thus any subcollection of the discarded lists is negligible,
even when $N$ is large.

\paragraph{\emph{Time choices.}}
For each edge $i$ record the signed time, the translate and the
two half-open $z$ cubes of side $L_i$ containing the label centers
(use $w_0,w_m$ at the outer ends). Consider only records occurring
in retained lists. At either end, witnesses in a given cube have
$Y$ diameter $O(L_i)$ by \eqref{tr:Z}, since $a+b\lesssim L_i$.
Using a single reference witness there, \eqref{tc:sparse} bounds
the number of times by $O(\sigma NL_i)$, with both signs allowed.
For each time there are $O(1)$ translates. For each translate the
opposite images have diameter $O(L_i)$, hence so do their $z$ coordinates
by \eqref{tr:Z} and $|P_0z|\approx|z|$.

Give distinct colors to different records whose cubes at either
corresponding end are within two grid steps in the maximum norm.
The preceding count bounds the degree by $O(\sigma NL_i)$,
so greedy coloring uses $O(\sigma NL_i)$ colors whenever a record occurs.
Fix one color per edge. Two witnesses within $L_i$ in $z$ at
either end have centers at most $L_i+O(b)<2L_i$ apart, hence the
same record.

\subsection{Propagation and summation}
Compare two witnesses with the colors, groups and scales fixed.
Write $f_i=|\Delta\zeta_i|$ even when the records differ, and put
$\rho_i=a/L_i\le2/C_{\rm sep}$. Suppose edge $i$ has equal records and
ends $j,k$ in either order. Subtract the critical point equations
in \eqref{tr:vel}. With $A$ the segment average of $-F_K''$, the
bounds on both $Y$ and $\mathfrak t/N$ in \eqref{tr:Z} give
\[
 \pm\mu A\Delta\zeta_i=P_0(\Delta z_j-\Delta z_k)
 +O(\gamma(d_j+d_k)+a(e_j+e_k)+b).
\]
Since $A$ is uniformly positive definite, $P_0^TA^{-1}P_0\gtrsim I$.
Multiplication by $P_0^TA^{-1}$ bounds $d_k$ in terms of
$|P_0^T\Delta\zeta_i|=|P_*^T\Delta \mathbf F_i|$ after absorption of
$O(\gamma d_k)$. Substituting back, we obtain
\begin{equation}\label{tr:edge}
 L_if_i\lesssim d_j+d_k+a(e_j+e_k)+b,\quad
 L_if_i+d_k\lesssim L_i|P_*^T\Delta \mathbf F_i|+d_j+a(e_j+e_k)+b .
\end{equation}
At an interior vertex $j$ denote the incident edges by $-,+$ in
either order. Then $v_j=\Y^T(\zeta_+-\zeta_-)$ is perpendicular to
$v$, has length $\gtrsim1$ by separation and has $(E,0)$ components
$O(\iota_0+Bh+N^{-1})$ by \eqref{tr:matching}. The term containing
$F_K$ costs $O(N^{-1})$ here. The columns of $(E,0)$ together with
$v,\nu$ form a uniformly nonsingular basis since $|v-\omega|\lesssim s$
and $|\omega_\parallel|\ge1/2$. Hence $|\nu\cdot v_j|\gtrsim1$.
Subtracting the stationarity conditions for the two witnesses
in the $y$ and $z$ directions, respectively, gives
\begin{equation}\label{tr:vertex}
 e_j\lesssim f_-+f_++d_j+Bh,\quad
 |P_*^T(\Delta \mathbf F_--\Delta \mathbf F_+)|\lesssim
 \gamma(f_-+f_++e_j)+d_j+Bh .
\end{equation}
Indeed $\Delta x_y=\nu\Delta G_y$ in the $y$ equation. The last
coordinate of $Z$ costs $O(N^{-1})=O(Bh)$, so
$|(\nu\cdot v_j)\Delta G_y|\lesssim f_-+f_++Bh$. By \eqref{mixed},
$|\Delta G_y|\ge ce_j-C(|\Delta y_j|+d_j)$.
Use \eqref{tr:Z} to absorb $O(ae_j)$. For the second bound use
$Z_z=P_*+O(\gamma)$, $|\Delta Z_z|\lesssim\gamma e_j+|\Delta y_j|+d_j$.

\paragraph{\emph{Propagation in either direction.}}
Let $+$ lead from $j$ to $k$. Put $D_j(L)=\min(1,d_j/L)$ and
$Q_j=e_j+f_++D_k(L_+)$. We claim that, independently of the
ratios of consecutive scales,
\begin{equation}\label{tc:f}
 Q_j\le 2C(f_-+D_j(L_+)+Bh).
\end{equation}
If $d_j\ge L_+$ this follows by boundedness. Otherwise the records on
$+$ agree. Divide the second inequality in \eqref{tr:edge} by $L_+$
and use \eqref{tr:vertex} to replace $P_*^T\Delta \mathbf F_+$ by
$P_*^T\Delta \mathbf F_-$ up to the indicated error. Since $b/L_+=\rho_+h$,
\[
 f_++D_k(L_+)\lesssim f_-+D_j(L_+)+Bh+
       (\gamma+\rho_+)(e_j+f_+)+\rho_+e_k .
\]
Using \eqref{tr:vertex} for $e_j$ and absorbing the small terms gives
$Q_j\le C(f_-+D_j(L_+)+Bh+\rho_+e_k)$ with $C\ge1$.

We remove the last term by induction from the fixed endpoint,
where $e_k=0$. If the edge beyond $k$ has scale $L'$, then
\[
 \rho_+D_k(L')\le
 \min\left\{\frac2{C_{\rm sep}},\frac a{L'}\frac{d_k}{L_+}\right\}
 \le\frac2{C_{\rm sep}}D_k(L_+).
\]
Thus the induction hypothesis at $k$ yields
\[
 C\rho_+e_k\le 2C^2\rho_+\big(f_++D_k(L')+Bh\big)
       \le (4C^2/C_{\rm sep})(Q_j+Bh).
\]
Taking $C_{\rm sep}\ge16C^2$ and absorbing proves \eqref{tc:f}.
Since either incident edge can be chosen as $+$, \eqref{tc:f} holds in both directions.

\paragraph{\emph{The edge blocks.}}
For edge $i$ let $\alpha_i$ be the pair of half-open grid cubes of
side $R_i=L_i h$ containing the two $z$ centers, with the given outer
points at the ends. Equal indices imply $d_j,d_k\lesssim R_i+b=o(L_i)$,
so the color fixes the record. If edge $l$ leads from $j$ away from
$i$ to $j'$, \eqref{tr:edge} and \eqref{tc:f} give
\begin{equation}\label{internalmatch}
 f_i\lesssim h+\rho_i(e_j+e_k),\qquad
 e_j+f_l+D_{j'}(L_l)\lesssim f_i+D_j(L_l)+Bh .
\end{equation}
To avoid a loss when $L_i\gg L_l$, keep the factor $\rho_i$. Using $d_j\lesssim L_i h$
in the second bound, we obtain
\[
 \rho_i D_j(L_l)\lesssim \frac a{L_i}\frac{L_i h}{L_l}=\rho_l h,
 \qquad \rho_i e_j\lesssim \rho_i f_i+Bh .
\]
Use this at both ends of $i$ in the first bound of \eqref{internalmatch},
with $e_j=0$ at a fixed endpoint. Since $\rho_i\le2/C_{\rm sep}$, absorption
gives $f_i\lesssim Bh$.

At vertex $j$, form the orthogonal direct sum
\[
 \mathcal H_j=\bigoplus_{(\alpha_j,\mathcal B_j,\alpha_{j+1})}
                   L^2(\mathcal B_j,\dd w_j)
\]
over the distinct triples occurring in retained lists, where $\mathcal B_j$
is the label. Fix $\alpha_i$ and consider one interior end $j$ of $i$.
The copies there are indexed by $(\mathcal B_j,\alpha_l)$. Choose
one witness for each copy, possibly from different lists.
Fix a $z$ fiber. Each witness for a label meeting this fiber lies
within $O(b)$ of it in $z$. Thus on this fiber $d_j\lesssim b$,
so $D_j(L_l)\lesssim b/L_l=\rho_l h$ regardless of $L_i/L_l$.
By \eqref{internalmatch} and \eqref{tr:Z},
\[
 e_j\lesssim Bh,\qquad |\Delta y_j|\lesssim Bb,\qquad
 d_{j'}\lesssim BhL_l ,
\]
where we used $Bh=o(1)$ to remove the truncation in $D_{j'}$.

The spacings $ch,cb$ in $r,y$ allow $O(B^2)$ labels, since only
$O(1)$ transverse $z$ boxes meet the fiber. For each label the cube
of $\alpha_l$ at $j$ is fixed by its center. The opposite centers
lie in a ball of radius $O(BhL_l+b)$, giving $O(B^{n_0})$ cubes of
side $L_lh$ since $b\le L_lh$. At a fixed outer endpoint there is
only one choice. Each label has $r$ length $O(h)$ and, at fixed
$r,z$, the bounds $|g_0|\lesssim s$ and $|(g_0)_y|\gtrsim1$ give
$y$ length $O(s)$. For fixed $\alpha_i$, let $m_*$ be the largest total
fiber mass at either end, counting each distinct triple once.
For arbitrary witnesses with this index,
$ae_j\lesssim a(Bh+D_j(L_l))\le Bb+\rho_l d_j$.
Moving within a label costs $O(b)$ in $Z,z$. We conclude at either interior end that
\begin{equation}\label{tr:rough}
 m_*\lesssim B^{n_0+2}sh,\qquad
 |\Delta Z_j-P_*\Delta z_j|\lesssim(\gamma+\rho_l)d_j+Bb .
\end{equation}

Factor out $K/(NL_i)$ on each edge, including the normalization
of its time weight. For an interior edge let $T_{i,\alpha_i}$
act between the two sums of copies with this index. Its kernel
on each pair of copies is $(K/L_i)^{n_0/2}e(K\Phi)c$.
The color and $\alpha_i$ fix the time and translate, so the same
smooth amplitude, including the bounded time weight, applies to
all copies. Set
$J_i=KR_i^2/L_i=L_i/a=R_i/b$.
The $z$ bases at both ends have diameter $O(R_i)$ since $b\le R_i$.
For $J_i\le B$ Schur's test gives
\[
 \|T_{i,\alpha_i}\|\lesssim m_*(K/L_i)^{n_0/2}R_i^{n_0}
 =m_*J_i^{n_0/2}\lesssim B^{2n_0+2}sh .
\]
For $J_i>B$ the images also have diameter $O(R_i)$ by \eqref{tr:rough},
since $Bb<R_i$. Divide the base and image increments by $R_i$.
The additive error is now $O(Bb/R_i)=O(B/J_i)$ and the linear part is $P_*$.
Since $R_i/L_i=h=o(1)$, the product of the two convex hulls in each
nonzero block stays in the enlarged phase chart. The rescaled mixed
Hessian of $K\Phi/J_i$ is $L_i\Phi_{ZZ'}$. Its derivatives of order
$p\ge1$ are $O_p(h^p)$ by smoothness in $(V/L_i,\mu/L_i)$.
Its $Y,Y'$ block $(L_i/\mu)(F_K''(\zeta))^{-1}$ is uniformly definite
on $\operatorname{im}P_0$.
The rescaled amplitude has uniformly bounded derivatives. Each
change of base variables contributes $R_i^{n_0/2}$ to the norm.
Since $(K/L_i)^{n_0/2}R_i^{n_0}=J_i^{n_0/2}$ and $J_i\le H$, \Lemref{lip} gives
\begin{equation}\label{tr:block}
 \|T_{i,\alpha_i}\|\lesssim_{\eps'} m_* B^{n_0}(K/L_i)^{n_0/2}R_i^{n_0} J_i^{-n_0/2+\eps'}
 \lesssim_{\eps'} B^{2n_0+2} H^{\eps'}sh .
\end{equation}

\begin{proof}[Proof of \Lemref{prop:timecolor}]
For each interior edge take the direct sum of $T_{i,\alpha_i}$
over $\alpha_i$. At the common vertex the two operators use the same
space $\mathcal H_j$. Insert the smooth partition function of
$\mathcal B_j$ and $|M_1m_0(Y)|^2$ once as a diagonal multiplier.

For fixed colors, groups and scales, every retained list determines
one chain of triples with matching indices. Conversely, the two
triples on an interior edge may come from different witnesses.
Their common $\alpha_i$ puts the centers at either end within
$O(L_i h)$, so both witnesses have the same record. Thus the
recombined edge has the prescribed time and translate. At an end
edge the outer point is fixed. The chain therefore gives an original
list, whose centers determine all indices and whose records determine
all colors. No nesting of the two grids is needed.

The diagonal multipliers vanish outside their labels, so each vertex
integral extends to the full chart with smooth cutoffs. A chain without
a common witness therefore gives a discarded integral. Each occurs
at most once, so Section~\ref{sec:chains} bounds their sum by a negligible
error before we estimate the products by color.

Each end edge gives a vector $v_{\rm end}$ in $\mathcal H_1$ or
$\mathcal H_{m-1}$ after removal of $K/(NL_i)$. The fixed outer
point and the adjacent label $\mathcal B$ determine the end index.
The other index has $O(H^{2n_0})$ choices since $L_lh\ge b\ge H^{-1}$
on the neighboring edge $l$. The kernel is $O(H^{n_0})$, so bounded
overlap of the labels gives
\[
 \|v_{\rm end}\|^2\lesssim
 H^{2n_0}\sum_{\mathcal B}H^{2n_0}|\mathcal B|\lesssim H^{4n_0}.
\]
Thus $\|v_{\rm end}\|\lesssim H^{3d}sh$ since $sh\ge H^{-2}$.
Restore the endpoint multipliers.
Each edge has $O(\sigma NL_i)$ colors and contributes a scalar
$K/(NL_i)$. Summing over colors, scales and groups using
\eqref{tr:block} bounds the product kernel by
\[
 C_{m,\eps',\delta} H^{6d}B^{m-1}
 \big((1+\log H)B^{2n_0+2}H^{\eps'}\sigma Ksh\big)^m .
\]
Choose $m$ with $6d/m<\eps/3$, then $(2n_0+3)\delta+\eps'<\eps/3$.
Take $C_{\rm sep},C_*$ large and the chart small as above. Schur's test,
$Ksh=\sqrt{K/H}$ and $1+\log H\lesssim_\eps H^{\eps/3}$ give \eqref{tc:word}.
\end{proof}

\subsection{Projected mass}\label{sec:coarsemass}
Fix $0<\beta<\min(\alpha,\kappa_1)/100$ and apply \Lemref{weighted:slice}
to the original cap. In particular $3\beta<\gamma_0$.
Let $V=\operatorname{im}P_0$. In the present range
$\varsigma=(r,z)$. On the level $g_0=u$ in $\supp M$ we have
\[
 |y_r|\lesssim a,\qquad |\partial_rY|\lesssim s+a,\qquad
 D_zY=P_0+O(\iota_0).
\]
Indeed $y_r=g_1/G_{ry}$, and $Y_r=O(s)$ before restriction to
the level. Thus \eqref{cone:keep} implies $|P_0^Tq|\gtrsim |q|$
for all remaining differences $0<|q|\le H^{3\beta}$, on taking
$\iota_0$ sufficiently small. Thus $|\pi_V q|\ge c_0|q|$ with
the same $c_0>0$ for every subcube center.

Now $r$ denotes a radius. For $0<r\le1$ partition the projected
frequencies into grid cubes $I$ of diameter $K'=1/r$.
Let $\mathcal M_I$ be the supremum in \eqref{def:mass} restricted
to the frequencies in $I$. For every measurable $E$,
\begin{equation}\label{pa:local}
 \mathcal M(E)\lesssim\max_I\mathcal M_I(\mathcal N_r(E)).
\end{equation}
Indeed, with the smoothing kernel of Section~\ref{slowsec},
$\mathbf1_E\lesssim\mathbf1_{\mathcal N_r(E)}*\phi_r$.
Write $f=\sum_I f_I$ according to the grid. By Fourier support only
cubes at distance at most $K'$ interact against this majorant.
Cauchy--Schwarz over the boundedly many neighbors of each cube and
translation invariance of $\mathcal M_I$ bound the integral by
$C\sum_I\mathcal M_I(\mathcal N_r(E))\|f_I\|_2^2$. Apply Parseval.

\begin{lemma}\label{prop:coarsemass}
For the remaining frequencies and any fixed $C>0$,
\begin{equation}\label{eq:coarsemass}
 \mathcal M(\Gamma_{Cr})\ltx r^2\qquad (H^{-3\beta}\le r\le1).
\end{equation}
\end{lemma}
\begin{proof}
First note a geometric consequence of \Lemref{geom2} valid for
every $a\le r\le1$. Taking the $(C+1)r$-neighborhood of the $Y$-image
of each sign piece in bounded lifts covers $\Gamma_{(C+1)r}$ by
$O_\delta(H^\delta)$ sets on each of which
\begin{equation}\label{thick}
 |\pi_{V^\perp}\Delta X|\lesssim_C r+\eta|\pi_V\Delta X| .
\end{equation}
Indeed, on each piece \eqref{comparison} gives
$|\Delta Y-P_0\Delta z|\lesssim a+(\iota_0+\ell_0)|\Delta z|$.
Use $|P_0z|\approx|z|$ and increase the error by $O_C(r)$
on thickening. Taking the chart small makes $\eta$ arbitrarily small.

By \eqref{pa:local} it suffices to consider a unit polynomial $f$ on one cube $I$. Write $X=(u,y)$ in $V\oplus V^\perp$ and
$(p-p_I)/K'=(t_p,q_p)$ for $p$ in a cube centered at $p_I$.
Since $K'\le H^{3\beta}$, the projection bound for differences gives
$|\Delta q|\le c_0^{-1}|\Delta t|$ and distinct $t_p$ are
$c_0/K'$ separated. Use the dot product phase at parameter $K'$ between
\[
 (u,y)\mapsto(u,Ay),\qquad t\mapsto(t_p,A^{-1}q_p)
 \quad (|t-t_p|\le c_0/(4K')).
\]
Relative to the inclusion of $V$, the slope errors are $O(A\eta)$
and $O(1/(Ac_0))$, with additive errors $O_{A,C}(1/K')$.
Take $A$ large and then $\eta$ small in \Lemref{lip}.
The mixed Hessian on $V$ is the identity and each output fiber
has area $O_C(r^2)$. Put the constant
$\widehat f(p)/|B_p|$ on each of the disjoint balls $B_p$ above.
The phase on $B_p$ is $(p-p_I)\cdot X$, so the output is $f$
up to modulation. The squared input norm is $O((K')^{d-3})$,
canceling $(K')^{-(d-3)}$ in the squared estimate. Sum
$O_\delta(r^2(K')^{2\delta})$ over the pieces and use $K'\le H$.
\end{proof}

\subsection{Separated pairs and averaging radii}\label{sec:pack}
Recombining cubes of diameter $K_0=H/(2J)$ costs $O(J)$.
We will gain $J^{-5/4}$ before recombination up to arbitrarily small
powers of $H$. The weights below change at most $\lceil4/\beta\rceil$
times. Take
\begin{equation}\label{pa:beta}
 \tau_*=\frac{\beta}{10\cdot 5^{\lceil4/\beta\rceil}},\qquad
 J=H^{\tau_*},\qquad K_0=H/(2J).
\end{equation}
For each prescribed loss $H^\eps$ choose $m,C_{\rm sep},C_*$
as in \Lemref{prop:timecolor}, then $C_*'$ large, the charts small
and $H$ large.
By construction $|\partial^l M|\lesssim_l s^{-l}$ and
$K_0s=T/(2J)\ge H^{\kappa_1/2}$. Applying \eqref{s:recomb} to the
remaining frequencies and \Lemref{weighted:slice} to the deleted ones gives
\begin{equation}\label{fi:recombine}
 D_Q(\Omega)\lesssim H^{-\gamma_0}+JD_{K_0}.
\end{equation}

\paragraph{\emph{Separating the pairs.}}
Start with any cube of diameter $K_0$ paired with itself. At generation
$l\ge0$ put $K=2^{1-l}K_0$, twice the current diameter. Stop with the remaining pairs when $U\le H^{\delta_0}$ in \eqref{sh:def}.
Otherwise subdivide both members of each touching pair into half-open
dyadic children. Set aside pairs of children with disjoint closures
and continue with the others. This partitions the ordered frequency
pairs. At each generation a parent touches at most $3^d$ parents,
so a child has at most $2^d3^d$ partners.

For each separated pair the parents fit in a cube of diameter $K$.
Center at a shell point of the pair. The graph bound gives
$|\xi'-\eta'|\gtrsim|\xi-\eta|\ge K/(4\sqrt d)$ for shell points
$\xi,\eta$ in the respective children. In $p/K$, mollify the indicators
of small fixed neighborhoods of these projections at a smaller fixed
scale. The cutoffs equal one on the respective sets and have separated
supports and bounded derivatives of every fixed order.

Fix this pair. In \eqref{def:mass} use the retained frequencies of
both parents. Since $K\le 2K_0$ and $H^2\le\lambda T$, we have
\begin{equation}\label{pa:range}
 K/H\le J^{-1},\qquad Ka=U^2>H^{2\delta_0},\qquad Na\ge T.
\end{equation}

\paragraph{\emph{Mass of the return balls.}}
To reach radii below $H^{-3\beta}$ we use returns at larger radii
and average a second time.

\begin{lemma}\label{pa:fine}
Let $a\le t\le H^{-3\beta}$ be dyadic. For a nonempty finite
$\mathcal X\subset\Gamma$ form $E_t$ as in \eqref{shiftmass} and set
\begin{equation}\label{pa:larger}
 \Delta_t=\max_{\substack{X\in\mathcal X\\H^{\beta/4}t\le r\le H^{-\beta}}}d_r(X)
 \qquad(r\ \text{dyadic}).
\end{equation}
Then
\begin{equation}\label{pa:mass}
 \mathcal M(E_t)\ltx t\big(H^{-2\beta}+\sqrt{\Delta_t}\big).
\end{equation}
\end{lemma}
\begin{proof}
Take dyadic $b_0\le R_0\le1$ with
\[
 b_0\le H^{-2\beta}<2b_0,\qquad R_0\approx H^{-2\beta}+\sqrt{\Delta_t}.
\]
This is possible since $d_r\le17$. By \eqref{pa:local} it suffices
to bound the mass by $O_{\!*}(tR_0)$ on
$D'=\mathcal N_t(E_t)\subset\Gamma_{(C_*'+C_5+1)t}$ for a unit polynomial
on one projected cube $I$ of diameter $K'=1/t$. Recenter at an occupied shell point
over $I$, keeping the axes, $\pi_V$ and $\Gamma$ fixed. This translates all projected frequencies by one integer vector,
preserving differences and pointwise moduli. The new center is
within $O(K)$ of the old one, so the slope $\theta'$ and $N'=\lambda/K'$ satisfy
\[
 |\theta'-\theta|\lesssim N^{-1},\qquad N'/N=Kt\ge U^2>H^{2\delta_0}.
\]
For $t\le\rho\le H^{-2\beta}$,
\begin{equation}\label{pa:pack}
 \sup_{Y_0}\#\{j\in\Z:|j|\le2N'\rho,\
 \dist(Y_0+j\theta',D')\le C_1H^{\beta/8}\rho\}
 \lesssim R_0^2 N'\rho .
\end{equation}
Choose dyadic $H^{\beta/4}\rho\le r<2H^{\beta/4}\rho$.
Since $N'\rho/(Nr)\gtrsim H^{2\delta_0-\beta/4}\gg1$ and $Nr\ge Na\ge T$,
split the time range into $O(N'\rho/(cNr))$ intervals of length at most $cNr$. In an interval containing a hit $j_0$, fix a return center
$X+l\theta$ within $C_1H^{\beta/8}\rho+(C_5+1)t$ of $Y_0+j_0\theta'$.
Map each hit $j$ in this interval to $k=j-j_0+l$.
This map is injective, and
\[
 X+k\theta-(Y_0+j\theta')
 =X+l\theta-(Y_0+j_0\theta')+(j-j_0)(\theta-\theta').
\]
Only $j-j_0$ multiplies the slope error. Since $D'\subset\Gamma_{(C_*'+C_5+1)t}$, we get
\[
 |k|\le cNr+8Nt\le8Nr,\quad
 \dist(X+k\theta,\Gamma)\le O(H^{\beta/8}\rho+t)+
 cNr|\theta'-\theta|\le C_*'r
\]
for small fixed $c$ and large $H$.
Since $H^{\beta/4}t\le r\le 2H^{-7\beta/4}\le H^{-\beta}$,
\eqref{pa:larger} bounds the count in this interval by
$Nr d_r(X)\lesssim NrR_0^2$. Summing over the intervals
proves \eqref{pa:pack}.

\emph{Averaging on the projected set.}
Use \eqref{An} with $(K',N',\theta')$ in place of $(K,N,\theta)$.
Keep the radius $t$ fixed and set the last coordinate $\mathfrak t=0$.
Take $Y(X)=X$, $M=\mathbf1_{D'}$ and a cutoff equal to one on the recentered cube. The shell identity
\eqref{cong} holds in these new coordinates.
Since $a\le t$, the cover \eqref{thick} applies to $D'$ at radius $t$.
Partition $D'$ into $O_\delta(H^\delta)$ measurable pieces in lifts
of diameter $<1/4$ subordinate to this cover. Over $\pi_V X$ each has
fiber area $O(t^2)$ and satisfies \eqref{prod:geo} with the inclusion
of $V$ and error $O(1/K')$. Apply \Lemref{products} with $c=2$ between
pieces and absorb their number in the arbitrarily small loss. Thus
\begin{equation}\label{pa:kernel}
 \|\mathcal K_j\|\ltx t^2(K')^2(1+K'|j|/N')^{-1}\approx t/\rho,\qquad
 \rho=\max(t,|j|/N'),\quad |j|\le N'.
\end{equation}
For $b_0\le r\le R_0$ let $E_r^{\rm short}$ be the part of $\mathcal A_r\mathcal A_r^*$ at
radius $r$ with $|j|\le N'b_0$. Use $\rho=t$ for $|j|\le N't$ and
dyadic shells $N'\rho/2<|j|\le N'\rho$ for $t<\rho\le b_0$.
Use \eqref{return} with target $D'$ and enlarged radius
$H^{\beta/8}\rho$, whose product with $K'$ is at least $H^{\beta/8}$.
By \eqref{pa:pack},
\[
 \|E_r^{\rm short}\|\ltx (N'r)^{-1}
 \sum_\rho(t/\rho) R_0^2 N'\rho\ltx tR_0^2/r .
\]

For $b_0\le r\le R_0$ we have $r\ge H^{-3\beta}$ and
$\mathcal N_{Cr}(D')\subset\Gamma_{C'r}$. Undoing the modulation,
\Lemref{prop:coarsemass} bounds the mass by $O_{\!*}(r^2)$.
Also $K'b_0\gtrsim H^\beta$ and $N'b_0\ge Nt\ge T$.
Thus \eqref{pa:kernel} and the short sum
allow \Lemref{bal:lemma} with $r_{\min}=b_0$, $u=1$, $\tau=R_0^2$ and
$C_{\rm av}=C_\eps H^\eps t$ for any fixed $\eps>0$.
At time zero the operator restricts the polynomial to $D'$, so its
squared norm is
$O_{\!*}(t(R_0+\max_{b_0\le r\le R_0}r))=O_{\!*}(tR_0)$.
\end{proof}

\paragraph{\emph{One choice of radius.}}
Set $\sigma_0=J^{-3/2}$ and $R_*=2^{\lfloor\log_2 J^{-3/4}\rfloor}$,
so $\sigma_0/R_*\approx R_*$. For large $H$,
$2C_{\rm sep}a\le H^{-\beta}< R_*<1/2$. This choice covers the diagonal,
since \eqref{one}, $H^2\le\lambda T$ and $K/H\le J^{-1}$ give
\[
 \|\mathcal K_0\|/N\ltx K^2/(\lambda T)\le(K/H)^2\le\sigma_0\sqrt{K/H}.
\]

If $t$ maximizes $d_r(X)/\varpi_r$, then
$d_r(X)\le17\varpi_r/\varpi_t$. To obtain $\Delta_t\lesssim\varpi_t^4$
in \Lemref{pa:fine}, it suffices to have $\varpi_r\le\varpi_t^5$
on the interval in \eqref{pa:larger}. For dyadic $a\le r\le R_*$ set
\[
 \varpi_r=
 \begin{cases}
 J^{-2\cdot5^{j(r)}}& (r\le H^{-\beta}),\\
 1& (r>H^{-\beta}),
 \end{cases}
 \qquad j(r)=\left\lfloor 4\log_H(Hr)/\beta\right\rfloor .
\]
Since $a\ge H^{-1}$, we have $0\le j(r)\le\lceil4/\beta\rceil$.
Thus $2\tau_*5^{j(r)}\le\beta/5$ by \eqref{pa:beta}, and
\begin{equation}\label{pa:decay}
 H^{-\beta/4}\le\varpi_r\le J^{-2}\quad(r\le H^{-\beta}),\qquad
 \varpi_r\le\varpi_t^5\quad(H^{\beta/4}t\le r\le H^{-\beta}),
\end{equation}
the second inequality following from $j(r)\ge j(t)+1$.

Take a smooth square partition on $\T^{d-1}$ at scale $a$ with
nonnegative cutoffs. Choose $X\in\Gamma$ in each support meeting
$\Gamma$ and apply \eqref{bal:select} with $r_{\min}=a$ and $R_0=R_*$.
A bounded coloring separates intersecting supports. Since
$J^{-3/2}\le\sigma_X\le17H^{\beta/4}$, there are $O((1+\log H)^2)$
classes. The sums $m_0$ of the cutoffs in each class satisfy
\[
 \sum_{m_0}m_0^2=1\ \text{on }\Gamma,\qquad
 0\le m_0\le1,\qquad |\partial^l m_0|\lesssim_l a^{-l}.
\]
Use \eqref{avg:def} on $W$ at $R=t$. Each $Y(w)$ lies within $O(a)$ of an incident representative. In each class,
\begin{equation}\label{fi:mass}
 \frac{\sigma \mathcal M(\mathcal U)}t\ltx R_*,\qquad
 d_r(X)\le\sigma\ (a\le r\le R_*),\qquad
 d_r(X)\le\sigma^2\ (a\le r\le H^{-\beta}).
\end{equation}
The last two bounds follow from $d_r(X)\le\sigma\varpi_r$ and
$\varpi_r\le J^{-2}\le\sigma_0$ on the fine scales.
If some $\sigma_X=\sigma_0$, then $t=R_*$ and $\sigma<2\sigma_0$, giving
the first bound. Otherwise \eqref{shiftmass} reduces it to bounding
$\mathcal M(E_t)/(t\varpi_t)$.
For $t>H^{-3\beta}$, use $E_t\subset\Gamma_{(C_*'+C_5)t}$ and
\eqref{eq:coarsemass}. The quotient is $O_{\!*}(t/\varpi_t)$, with
$t/\varpi_t=t\le R_*$ if $t>H^{-\beta}$ and
$t/\varpi_t\le H^{-3\beta/4}\le R_*$ otherwise.
For $t\le H^{-3\beta}$, maximality and \eqref{pa:decay} give
$\Delta_t\le17\varpi_t^4$. Since $H^{-2\beta}\le\varpi_t^2$,
\eqref{pa:mass} bounds the quotient by $O_{\!*}(\varpi_t)$ and $\varpi_t\le J^{-2}$.

\subsection{Summation}
For a separated pair let $S_\ell$ and $\widetilde S_\ell$, $\ell=1,2$,
denote the child restrictions with multipliers $M$ and $M_i m_0(Y)$,
respectively. Fix $i$ and the class $m_0$. Use the same $\mathcal U$
from $W$ and the frequencies of both parents in $\mathcal M(\mathcal U)$.
By \eqref{pa:range}, $Kt\ge Ka>H^{2\delta_0}$ and $Nt\ge T$, so
\eqref{fi:dom} applies at $R=t$. In $2\mathcal M(\mathcal U)\mathcal A_t\mathcal A_t^*$ let $L_\ell$
be the self-adjoint sum over $C_{\rm sep}a<|j|/N\le t$ for child $\ell$.
Let $r_0$ be the larger remainder norm, including errors.
For each $\eps>0$ and $m$ chosen as above we claim, up to negligible errors,
\begin{equation}\label{fi:word}
 \widetilde S_\ell\widetilde S_\ell^*\le L_\ell+r_0 I,\qquad
 r_0+\|(L_1L_2)^{m/2}\|^{1/m}
 \lesssim_\eps H^\eps\frac{\sigma \mathcal M(\mathcal U)}t\sqrt{K/H}.
\end{equation}

Each coefficient is $O(\mathcal M(\mathcal U)/(Nt))$. The diagonal estimate in Section~\ref{sec:pack} and $\sigma_0\le\sigma$ give the required estimate for $j=0$.
For $0<|j|/N\le\min(t,C_{\rm sep}a)$ use \eqref{return} with
$r$ dyadic in $[C_{\rm sep}a,2C_{\rm sep}a]$. Since $r\le H^{-\beta}$,
moving $O(a)$ to the representative $X$ leaves at most
$Nr d_r(X)\lesssim\sigma^2 Na$ terms at either endpoint by \eqref{fi:mass},
even if $r>t$. For each such set $\mathcal J_w$ of returns, sum the largest weights
allowed by \eqref{one} to get
\[
 \frac1N\sum_{j\in\mathcal J_w}\|\mathcal K_j\|
 \ltx\frac1N\sum_{1\le j\le C\sigma^2 Na}
       \frac{K/T}{\sqrt{1+Kj/N}}
 \lesssim\frac{\sigma\sqrt{Ka}}T=\sigma\sqrt{K/H}.
\]

For $t\le C_{\rm sep}a$ both $L_\ell$ vanish. Otherwise each shell
$C_{\rm sep}a/2\le L\le t$ has at most $NL d_L(X)\le\sigma NL$ returns,
since $C_*'L$ covers both $C_*L$ and $2C_1L$ after the $O(a)$ displacement.
For $i=1$ this verifies \eqref{tc:sparse}. Factor out
$O(\mathcal M(\mathcal U)/t)$ from each $L_\ell$ and apply \Lemref{prop:timecolor}
with coefficients bounded by $1/N$ and $\sigma\ge J^{-3/2}\ge H^{-1}$.
For $i=2$, \eqref{return} at $2L$ and \eqref{act:prod} bound each shell by
$O_{\!*}((\sigma\mathcal M(\mathcal U)/t)\sqrt{K/H})$. Summing the
$O(\log H)$ shells and multiplying the norms proves \eqref{fi:word}.
Since $K/H\le J^{-1}$ and $\sigma \mathcal M(\mathcal U)/t\ltx R_*\le J^{-3/4}$,
the right side of \eqref{fi:word} is $O_\eps(H^{2\eps}J^{-5/4})$.
Both children lie in the original $K_0$ cube and $|M_im_0|\le M$,
so $\|\widetilde S_\ell\|^2\le D_{K_0}$. Apply \Lemref{alg} with $r=r_0$.
The common modulation cancels in $\widetilde S_1^*\widetilde S_2$.
Since $\sum_{i,m_0}|M_i m_0(Y)|^2=M^2$, we have
$S_1^*S_2=\sum_{i,m_0}\widetilde S_1^*\widetilde S_2$.
Summing over $i$ and the $O((1+\log H)^2)$ classes gives
\begin{equation}\label{fi:cross}
 \|S_1^*S_2\|\ltx J^{-5/4}+J^{-5/8}\sqrt{D_{K_0}} .
\end{equation}

\paragraph{\emph{The stopping scale.}}
Average each remaining cube operator $S_{\rm stop}$ with multiplier
$M$ over $0\le n\le N$. By monotonicity,
$N^{-1}\sum_{1\le j\le N}(1+Kj/N)^{-1}\le K^{-1}\log(1+K)$.
Using the first bound of \Lemref{two} on the diagonal and the second off it gives
\[
 \|S_{\rm stop}\|^2\ltx\frac{K^2}{\lambda T}+sK\log(2K)
 \lesssim (U/T)^4+(U^2/T)\log(2K)\ltx H^{-\kappa_1/2}.
\]
Here $K/H=(U/T)^2$, $sK=U^2/T$, $U\le H^{\kappa_1/4}$ and $T>H^{\kappa_1}$.
Cauchy--Schwarz gives the same bound for each remaining pair. For unit input,
bounded degree and Cauchy--Schwarz bound the sum of products of paired norms by
$O_d(1)$ per generation. Sum the stopping bound and
\eqref{fi:cross} over $O(\log H)$ generations. Since $H^{-\kappa_1/2}\le J^{-2}$,
Young's inequality gives
\[
 D_{K_0}\lesssim_\eps H^\eps
 \big(J^{-5/4}+J^{-5/8}\sqrt{D_{K_0}}\big)
 \quad\Longrightarrow\quad D_{K_0}\lesssim_\eps H^{2\eps}J^{-5/4}.
\]
With $\eps=\tau_*/40$ we get $JD_{K_0}\lesssim J^{-1/5}$.
The proposition follows from \eqref{fi:recombine}.\hfill$\square$

\normalsize
\section{Proof of \Thmref{flat}}\label{sec:flat}

We reduce \eqref{flatest} to a lattice point count and prove it
by the determinant method \cite{BP,BL}.

It suffices to show that for every unit vector $\nu\in\R^d$ and $z\in\nu^\perp$,
\begin{equation}\label{projection}
 n:=\#\{\xi\in E_\lambda:|\pi_{\nu^\perp}\xi-z|\le1\}
 \lesssim_d\mathcal L(\lambda)^{d-1}.
\end{equation}
Indeed, lift a small piece of $\Sigma$ to a hyperplane of normal
$\nu$. After translation, a smooth compactly supported majorant on
$\nu^\perp$ gives a Gram matrix for \eqref{fourier} with entries bounded by
\[
 C_{A,\Sigma}\big(1+|\pi_{\nu^\perp}(\xi-\eta)|\big)^{-A},\qquad
 \xi,\eta\in E_\lambda .
\]
Cover $\nu^\perp$ by unit balls with bounded overlap. By
\eqref{projection}, for $A>d$ the absolute row and column sums are
$O_\Sigma(\mathcal L(\lambda)^{d-1})$. Schur's test and a finite
cover give \eqref{flatest}.

Suppose $n>0$. Unit separation gives $n\lesssim_d\lambda$ by packing
in the tube of length $2\lambda$ and radius one. For each point write
$\xi=z+x\nu+y$, $y\in\nu^\perp$. Then
\begin{equation}\label{quadratic}
 |x|\le\lambda,\qquad |y|\le1,\qquad
 x^2=-|y|^2-2z\cdot y+\lambda^2-|z|^2 .
\end{equation}
Write $\xi^\alpha=\prod_i\xi_i^{\alpha_i}$ and $\alpha!=\prod_i\alpha_i!$ for
$\alpha\in\Z_{\ge0}^d$. Use the polynomials
\[
 P_\alpha(\xi)=\prod_{i=1}^d\binom{\xi_i}{\alpha_i},\qquad
 \binom{t}{a}=\frac{1}{a!}\prod_{l=0}^{a-1}(t-l)
 \quad(a\in\Z_{\ge0}).
\]
The evaluation columns are integral, since
$\binom{-q}{a}=(-1)^a\binom{q+a-1}{a}$ for positive integers $q$.
Their leading terms $\xi^\alpha/\alpha!$ show that the polynomials
span all polynomials. Interpolation in a linear functional separating
the points gives column rank $n$. Scan in nondecreasing total degree,
retaining each independent column until we have an $n\times n$
matrix $M$. Then $|\det M|\ge1$.

For each retained column of degree $j=|\alpha|$, the evaluations of
all polynomials of lower degree lie in the span of earlier columns.
We may therefore replace $P_\alpha$ by its leading term
\[
 \frac{1}{\alpha!}\prod_{i=1}^d(x\nu_i+y_i)^{\alpha_i}
\]
and each factor $x^2$ by $-|y|^2$. Indeed, $x^2+|y|^2$ is affine in $y$
by \eqref{quadratic}, so each substitution adds a polynomial of degree
at most $j-1$ and preserves the determinant. After repeated substitution each of the $2^j$
terms in the expanded numerator contains at most one factor $x$
and is bounded by $\lambda$. The column norm is therefore at most
\[
 \sqrt n\,\lambda\,\frac{2^j}{\alpha!}
 \le\sqrt n\,\lambda\,\frac{(2d)^j}{j!}.
\]

For fixed $d$ and sufficiently large $\lambda$, take
\[
 J=\lceil5\mathcal L(\lambda)\rceil,\qquad
 J\log\big(J/(2\mathrm e d)\big)=(5+o(1))\log\lambda\ge4\log\lambda .
\]
Since $n\lesssim_d\lambda$ and $(2d)^j/j!\le\mathrm e^{2d}$, all column norms
are at most $\lambda^2$. For $j\ge J$, $j!\ge(j/\mathrm e)^j$ makes
them at most $\lambda^{-2}$.
Let $r$ count the retained columns of degree less than $J$.
Write $w\in\R^{d-1}$ for the coordinates of $y$ in an orthonormal basis
of $\nu^\perp$. By \eqref{quadratic} these columns lie in the span of
the evaluations of $x^a w^\beta$ with $a=0,1$ and
$\beta\in\Z_{\ge0}^{d-1}$, $|\beta|<J$. Hence $r\le2J^{d-1}$.
Hadamard's inequality gives
\[
 1\le|\det M|\le\lambda^{2r-2(n-r)},\qquad
 n\le2r\le4J^{d-1}.
\]
This proves \eqref{projection}.\hfill$\square$

\bigskip
\noindent\textbf{Conflicts of Interest}\space The authors declare that there are no conflicts of interest.

\medskip

\noindent{\bf AI disclosure}
During the preparation of this manuscript, the authors used ChatGPT
and Codex to discuss possible proof strategies, assist in drafting and
checking parts of the mathematical arguments, organize references,
and improve the clarity and readability of the exposition.
The authors take responsibility for the mathematical arguments
and the content of the manuscript.

\end{document}